\pdfoutput=1
\documentclass[a4paper,11pt]{article}
\usepackage[T1]{fontenc}
\usepackage{lmodern}
\usepackage[margin=2.7cm]{geometry}
\usepackage{amssymb,amsthm,mathtools}
\usepackage{dsfont}
\usepackage{placeins}
\usepackage{graphicx}
\usepackage{tikz-cd}

\usepackage{authblk}

\usepackage[
backend=biber,
maxnames=10,
giveninits=true,
style=numeric-comp,
sorting=nyt,
sortcites=true,
doi=true,
url=true,
isbn=true,
eprint=false,
]{biblatex}
\AtBeginBibliography{\emergencystretch=2em}

\usepackage[hidelinks]{hyperref}

\newtheorem{thm}{Theorem}
\newtheorem{lem}[thm]{Lemma}
\newtheorem{prop}[thm]{Proposition}
\newtheorem{cor}[thm]{Corollary}
\newtheorem{defi}[thm]{Definition}
\theoremstyle{remark}
\newtheorem{rem}[thm]{Remark}
\theoremstyle{definition}
\newtheorem*{exa}{Example}

\newcommand{\T}{\mathbb{T}}
\newcommand{\N}{\mathbb{N}}
\newcommand{\Z}{\mathbb{Z}}
\newcommand{\R}{\mathbb{R}}
\newcommand{\bu}{\mathbf{u}}
\newcommand{\bv}{\mathbf{v}}
\newcommand{\bm}{\mathbf{m}}
\newcommand{\bk}{\mathbf{k}}
\newcommand{\bn}{\mathbf{n}}
\newcommand{\bj}{\mathbf{j}}
\newcommand{\bx}{\mathbf{x}}
\newcommand{\by}{\mathbf{y}}
\newcommand{\Id}{\mathrm{Id}}

\newcommand{\cD}{\mathcal{D}}
\newcommand{\Hmix}{H^r_{\mathrm{mix}}}
\newcommand{\SG}{\mathrm{SG}}
\newcommand{\diffd}{\mathrm{d}}
\newcommand{\tE}{\widetilde{E}}
\newcommand{\Ablend}{A_N^{\mathrm{blend}}}
\newcommand{\cM}{\mathcal{M}}
\newcommand{\Sp}{\norm{(2^{r\abs{\bv}_1}f_{\bv})}_{L_p(\ell_2)}}

\DeclarePairedDelimiter{\norm}{\lVert}{\rVert}
\DeclarePairedDelimiter{\abs}{\lvert}{\rvert}

\title{Sparse grids corrected by digital nets: optimal explicit sampling recovery of functions with bounded mixed derivative in $L_p$}

\author[a,b]{Bernd Käßemodel%
	\thanks{Author emails: bernd.kaessemodel@math.tu-chemnitz.de,
		sebastian.neumayer@math.tu-chemnitz.de,\newline
		tino.ullrich@math.tu-chemnitz.de.}%
	\textsuperscript{,}}
\author[a]{Sebastian Neumayer\protect\footnotemark[1]\textsuperscript{,}}
\author[a]{Tino Ullrich\protect\footnotemark[1]\textsuperscript{,}}
\affil[a]{Chemnitz University of Technology, Faculty of Mathematics}
\affil[b]{Leipzig University, Faculty of Mathematics and Computer Science}
\date{\today}

\begin{document}
	\maketitle

\begin{abstract}
We study the optimal recovery of functions from the Sobolev spaces $\mathbf W^r_p$ with bounded mixed derivative from finitely many function values, with the error measured in $L_p$, $1<p<\infty$.
In $d$ variables, every linear algorithm that only uses the $m$ nodes of a sparse grid loses a factor $(\log m)^{(d-1)/2}$ compared with the linear widths, which bound all linear sampling algorithms from below.
For $p=2$, least squares methods on random points attain the order of the linear widths.
These methods rely on the Hilbert space structure of $L_2$.
In this paper, we reach this order for all $1<p<\infty$.
For $\mathbf W^r_p(\T^2)$ with $\max\{1/p,1/2\}<r<1$, we construct an explicit linear sampling algorithm that achieves
the optimal order $m^{-r}(\log m)^r$ with $m$ function values. Its nodes consist of a sparse grid and $O(m)$ additional points from scaled
Hammersley sets, which are digital nets.
The algorithm corrects the sparse-grid interpolant by the Haar components of its error, which are integrals approximated by quasi-Monte Carlo rules on the nets.
Applied to the error of trigonometric sparse-grid interpolation, this Haar correction gives the optimal order for every $r>\max\{1/p,1/2\}$.
The nodes and the algorithm do not depend on $p$ and $r$.
The construction extends to all $d\ge2$ and gives the optimal order $m^{-r}(\log m)^{(d-1)r}$ there.

\noindent\textbf{Lean certificate}: \url{https://github.com/Zeppo1994/sparse-grid-certificate}
\end{abstract}
	\section{Introduction}\label{sec:intro}
We consider the recovery of a function $f$ on the torus $\T^d=\R^d/\Z^d$ from finitely many function values, with the error measured in $L_p$, $1<p<\infty$.
For a space $F$ continuously embedded into $C(\T^d)$, the linear sampling numbers are given by
\begin{align}\label{eq:linear-sampling}
	g^{\mathrm{lin}}_m(F,L_p)=\inf_{\bx_1,\dots,\bx_m\in\T^d}\ \inf_{\psi_1,\dots,\psi_m\in L_p}\ \sup_{\norm f_F\le1}\Bigl\|f-\sum_{i=1}^mf(\bx_i)\psi_i\Bigr\|_p .
\end{align}
In this paper, we focus on the Sobolev spaces $\mathbf W^r_p$ with bounded mixed fractional derivatives (as defined in Section~\ref{sec:spaces}).
For $p=2$, they are the spaces $\Hmix=\mathbf W^r_2$.
In $d$ variables, the linear widths of the unit ball of $\mathbf W^r_p$ in $L_p$ are a lower bound for $g^{\mathrm{lin}}_m$, which is of order \smash{$m^{-r}(\log m)^{(d-1)r}$}, see \cite{Te93} and \cite[Sect.~4.5]{DTU}.
We will provide the matching upper bound.

The classical deterministic approach is Smolyak's algorithm \cite{Sm63} on a sparse grid, see \cite{BG,BNR00,Du91,NR96,Te93}.
In the following, let $I^{\SG}_N$ denote the sparse-grid interpolant of level $N$ based on the $m\asymp2^NN^{d-1}$ nodes.
For $\mathbf W^r_p$ with $1<p<\infty$ and $\max\{1/p,1/2\}<r<1$, the piecewise-constant sparse-grid interpolant has the sharp bound
\begin{equation}\label{f0}
	\sup_{\norm f_{\mathbf W^r_p}\le1}\norm{f-I^{\SG}_Nf}_p\asymp2^{-rN}N^{(d-1)/2}\asymp m^{-r}(\log m)^{(d-1)(r+1/2)} .
\end{equation}
The upper bound in \eqref{f0} follows by applying Cauchy-Schwarz to the tail of the sampling representation and using Proposition~\ref{prop:pieces} in $d$ variables. For related sparse-grid estimates, see \cite{Sickel2002,Sickel2006,Du11,SU07,SU11,U08}, \cite[Ch.~5]{DTU} and the references therein.
For $r>\max\{1/p,1/2\}$, \cite[Cor.~4.2]{Du18} gives the same lower bound for any linear sampling algorithm based on these sparse-grid nodes.
Thus, those nodes give a loss of order $(\log m)^{(d-1)/2}$ for every $r>\max\{1/p,1/2\}$.

For $p=2$, this gap has been closed with random points.
First, in \cite{KU}, it was shown that weighted least squares on random points achieve rates close to the best linear method with arbitrary linear information, see also \cite{KUV21}.
Subsampling these via the solution of the Kadison-Singer problem reduces the sample count to a constant multiple of the dimension of the approximation space \cite{NSU,Te21}.
The resulting error bound has an extra factor of $(\log m)^{1/2}$.
By a further refinement of this technique, this factor was removed in \cite{DKU}, leading to the optimal order.
The subsampling step of \cite{NSU} has been made constructive in \cite{BSU}, again with the additional factor $(\log m)^{1/2}$.
For fixed $d$ and $r_0>1/2$, \cite[Thm.~21 and Example~29]{CDKU26} give a randomized construction that runs in expected polynomial time and yields points attaining the optimal $L_2$ rate for every $r\ge r_0$.
These results hold for general reproducing kernel Hilbert spaces.
On the other hand, they are tied to the error in $L_2$, since least squares methods and subsampling rely on the Hilbert space structure.
For extensions to other norms, we refer to \cite{KPUU}, and for a comparison of sampling designs see \cite{MPU26}.

We first consider $d=2$, where the lower bound is of order $m^{-r}(\log m)^r$ and the sparse grid loses a factor $(\log m)^{1/2}$.
We close this gap for all $1<p<\infty$ by adding $O(m)$ explicitly constructed points from scaled Hammersley sets to the sparse grid.
For $r<1$, the orthogonal Haar projection $P_N$ onto the dyadic hyperbolic cross $\{\bu\in\N_0^2:\abs{\bu}_1\le N\}$ attains the target error $O(2^{-rN})$ at rank comparable to the sparse-grid sample count (Lemma~\ref{lem:projection}).
Since $P_N$ reproduces the sparse-grid interpolant, we have
\begin{equation}\label{eq:PNintro}
	P_Nf=I^{\SG}_Nf+P_N\bigl(f-I^{\SG}_Nf\bigr).
\end{equation}
It therefore suffices to approximate the projected residual to accuracy $O(2^{-rN})$ from $O(m)$ additional function values.
The Haar components of this residual are computed via integrals, and the Haar sampling algorithm $A_N$ in \eqref{eq:ANintro} approximates them from function values.
For general $r>\max\{1/p,1/2\}$, we start from the trigonometric sparse-grid interpolant $T_N$ and apply the Haar sampling algorithm to its residual, giving the \emph{blended sampling algorithm} $\Ablend f=T_Nf+A_N(f-T_Nf)$.

\begin{thm}\label{thm:main}
	For every $N\in\N_0$, the Haar sampling algorithm $A_N$ and the blended sampling algorithm $\Ablend$ are linear sampling operators based on the same set $X_N\subset (2^{-N}\Z^2)\cap[0,1)^2$, with $\abs{X_N}\le C\,2^N(N+1)$.
	For all $1<p<\infty$, $r>\max\{1/p,1/2\}$ and $f\in\mathbf W^r_p(\T^2)$, it holds
	\begin{equation}\label{eq:main-trig-error}
	\norm{f-\Ablend f}_p\le C_{p,r}\,2^{-rN}\norm f_{\mathbf W^r_p}.
	\end{equation}
	For $r<1$, the Haar sampling algorithm $A_N$ satisfies the same estimate.
	Consequently, we get $g^{\mathrm{lin}}_m(\mathbf W^r_p,L_p)\asymp m^{-r}(\log m)^r$.
	The nodes and both operators depend only on $N$, and not on $p$ or $r$.
\end{thm}

For $p=2$, the theorem gives a deterministic and constructive proof of the optimal order known from \cite{DKU}.
For $p\ne2$, the sharp order of $g^{\mathrm{lin}}_m(\mathbf W^r_p,L_p)$ was, to our knowledge, not known before.
Least squares methods on random points can also be analyzed in $L_p$, but for \smash{$\mathbf W^r_p$} in $L_p$ they only give the rate $m^{-(r-t)}(\log m)^{r-t}$ with $t=\abs{1/p-1/2}>0$, see \cite{KPUU}.
This loss grows as $p\to1$, while $\Ablend$ attains the optimal order for all $r>\max\{1/p,1/2\}$.
Instead of orthogonality, our error analysis uses the Littlewood-Paley characterization of the Haar system and pointwise maximal function bounds.
In the language of \cite{MPU26}, Theorem~\ref{thm:main} provides a new linear and constructive sampling design for $\mathbf W^r_p$ in $L_p$ for $d=2$.
Its generalization to $d\ge2$  attains the optimal order $\smash[t]{m^{-r}(\log m)^{(d-1)r}}$ (Corollary~\ref{cor:trig}), settling Outstanding Open Problem~1.4 in \cite{DTU} for $r>\max\{1/p,1/2\}$.

The projected residual $P_N(f-I^{\SG}_Nf)$ contains contributions from selected pairs $(\bu,\bv)$ consisting of a Haar level $\abs{\bu}_1\le N$ and a sampling level $\abs{\bv}_1>N$.
For $r<1$, we can omit pairs with nearby levels because their combined contribution is small (Lemma~\ref{lem:schur}).
The means on dyadic rectangles of shape $\bm$ determine the Haar components at levels $\bu\le\bm$.
One such grid for the whole hyperbolic cross needs at least $2^{2N}$ rectangles.
To reduce this count, we group the remaining pairs, the \emph{far pairs}, into $O(N)$ Whitney blocks and use one coarser rectangle shape per block (Section~\ref{sec:corrected}).
More precisely, the Haar sampling algorithm $A_N\colon C(\T^2)\to\operatorname{ran}P_N$ is given by
\begin{equation}\label{eq:ANintro}
	A_Nf=I^{\SG}_Nf+\sum_{\gamma\in\Gamma_N}\Delta_{U_\gamma}\,\tE_\gamma\,Q_{V_\gamma}\bigl(f-I^{\SG}_Nf\bigr).
\end{equation}
Each block $\gamma$ uses boxes $U_\gamma$ of Haar levels and $V_\gamma$ of sampling levels, and a rectangle shape $\bm_\gamma$ satisfying $\bu\le\bm_\gamma\le\bv$ on the block (Section~\ref{sec:corrected}).
The filter $Q_{V_\gamma}$ selects the sampling pieces at levels in $V_\gamma$.
Then, applying \smash{$\tE_\gamma$} gives a step function based on one Hammersley average per rectangle of shape $\bm_\gamma$.
Finally, $\Delta_{U_\gamma}$ extracts the Haar components at levels in $U_\gamma$.
With exact means, \eqref{eq:ANintro} gives the Haar projection $P_Nf$ up to the omitted pairs.

\begin{figure}[ht]
	\centering
	\includegraphics{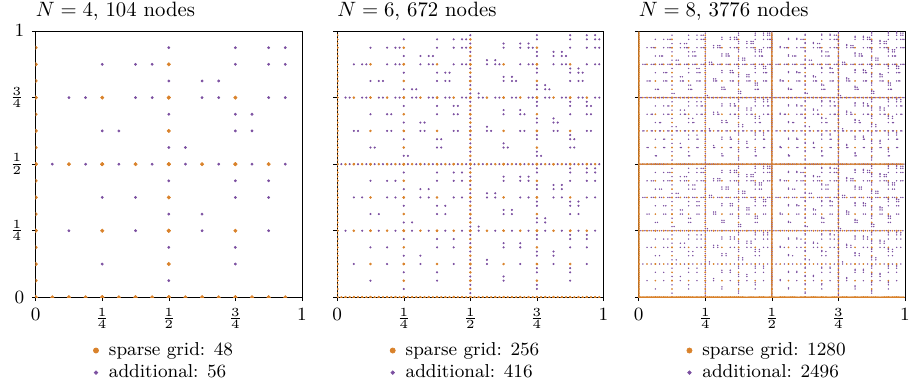}
	\caption{Net-corrected sparse grids for $N=4,6,8$.}\label{fig:nodes}
\end{figure}

The blocks are built from a Whitney decomposition.
Classically, a Whitney \cite{Wh34} decomposition partitions an open set $\Omega\subsetneq\R^n$ into dyadic cubes whose side length is comparable to their distance from the complement of $\Omega$, see also \cite[Ch.~VI]{St70} and \cite[App.~J]{Gr14}.
For the level pairs $(u,v)$ with $u\le v$ in each coordinate, the boundary is the diagonal $u=v$.
The dyadic tiles therefore have size comparable to $1+v-u$ (Section~\ref{sec:tiles}).
To our knowledge, a Whitney decomposition of the index set has not been used in this context before.
We call the set $X_N$ of nodes the \emph{net-corrected sparse grid} of level $N$, see Figure~\ref{fig:nodes} for example configurations.

\paragraph{Outline}
Section~\ref{sec:spaces} defines the function spaces and introduces two decompositions of a function into piecewise constant building blocks.
These are the hierarchical sampling representation, which only uses function values, and the orthogonal Haar decomposition, in which we measure the error.
Section~\ref{sec:whitney} gives the Whitney geometry and quadrature rules, defines the Haar sampling algorithm and proves its error bound.
Section~\ref{sec:dimension} extends the Haar sampling algorithm to every fixed $d\ge2$, and Section~\ref{sec:trig} combines it with trigonometric interpolation to the blended sampling algorithm for arbitrary smoothness.
Finally, Section~\ref{sec:num} compares the Haar and blended sampling algorithms with sparse-grid interpolation.

\paragraph{Notation.}\label{sec:notation} As usual, $\N$, $\N_0$, $\Z$ and $\R$ denote the positive integers, the non-negative integers, the integers and the real numbers, respectively.
We use $[0,1)$ as the set of representatives for $\T=\R/\Z$.
Points in several variables and multi-indices are written in boldface.
Inequalities between multi-indices are meant coordinatewise.
For $\bj=(j_1,\dots,j_d)\in\Z^d$, we set $\abs{\bj}_1\coloneqq\sum_{i=1}^d\abs{j_i}$ and $2^{\bj}\coloneqq(2^{j_1},\dots,2^{j_d})$.
For dyadic grids and tensor-product operators, we use the same notation in every dimension.
The indicator function of a set $B$ is denoted by $\mathds{1}_B$.
Unless stated otherwise, $C$ denotes a positive constant that may depend on $p$ and $r$, in $d$ variables also on $d$, and may change from line to line.
For two expressions $A$ and $B$, such as norms or counts, we write $A\lesssim B$ if $A\le CB$ with such a constant $C$, and $A\asymp B$ if $A\lesssim B$ and $B\lesssim A$.

	\section{Function spaces and hierarchical decompositions}\label{sec:spaces}
We identify functions on $\T^2$ with functions on $\R^2$ that are $1$-periodic in each variable, and with their restrictions to $[0,1)^2$.
We use the Lebesgue measure on $[0,1)^2$, and for $1\le p<\infty$ we put
\begin{equation}
	\norm f_p\coloneqq\biggl(\int_{[0,1)^2}\abs{f(\bx)}^p\,\diffd\bx\biggr)^{1/p},\qquad\norm f_\infty\coloneqq\sup_{\bx\in[0,1)^2}\abs{f(\bx)} .
\end{equation}
Let $f\in L_1(\T^2)$ and $\bn\in\Z^2$.
Then, the $\bn$-th Fourier coefficient of $f$ is given by
\begin{equation}
	\hat f(\bn)\coloneqq\int_{[0,1)^2}f(\bx)\,e^{-2\pi i\,\bn\cdot\bx}\,\diffd\bx.
\end{equation}
For $\bk\in\N_0^2$, the dyadic block of $f$ is defined by
\begin{equation}\label{eq:fourier-blocks}
	\delta_{\bk}f(\bx)\coloneqq\sum_{\bn\in\rho(\bk)}\hat f(\bn)\,e^{2\pi i\,\bn\cdot\bx},\qquad\rho(\bk)\coloneqq\bigl\{\bn\in\Z^2:\ \lfloor2^{k_i-1}\rfloor\le\abs{n_i}<2^{k_i},\ i=1,2\bigr\},
\end{equation}
and we put $\delta_{\bk}f\coloneqq0$ for $\bk\in\Z^2\setminus\N_0^2$.
For $1<p<\infty$, the expansion $f=\sum_{\bk}\delta_{\bk}f$ converges in $L_p$ whenever $f$ has smoothness $r>0$ in the sense of the following definition.

\begin{defi}\label{def:W}
	Let $1<p<\infty$ and $r \geq 0$.
	The Sobolev space $\mathbf W^r_p=\mathbf W^r_p(\T^2)$ with bounded mixed derivative, also called the Sobolev space of dominating mixed smoothness, consists of all $f\in L_p(\T^2)$ with
	\begin{equation}\label{eq:mixed-sobolev-norm}
		\norm f_{\mathbf W^r_p}\coloneqq\biggl\|\Bigl(\sum_{\bk\in\N_0^2}2^{2r\abs{\bk}_1}\abs{\delta_{\bk}f}^2\Bigr)^{1/2}\biggr\|_p<\infty .
	\end{equation}
\end{defi}

By the Littlewood-Paley theorem, this definition is equivalent to the classical one via mixed fractional derivatives \cite[Ch.~3]{DTU}.
For $r>1/p$, the space $\mathbf W^r_p$ is continuously embedded into the space of continuous $1$-periodic functions $C(\T^2)$, see \cite[Ch.~3]{DTU}.
Thus, every $f\in\mathbf W^r_p$ has a continuous representative, and point evaluations, hence sampling algorithms, are meaningful on $\mathbf W^r_p$.
For the analysis of the Haar sampling algorithm $A_N$, we fix $1<p<\infty$ and $\max\{1/p,1/2\}<r<1$.

We require two representations of a function $f$.
The \emph{sampling representation} $f=\sum_{\bv}f_{\bv}$ is a piecewise constant analogue of the Faber-Schauder expansion, with pieces given by mixed first differences of finitely many dyadic samples.
Such hierarchical representations \cite{BG} have been used to characterize function spaces \cite{Tr10,Du11}, including spaces of dominating mixed smoothness via trigonometric interpolation \cite{BU} and Faber-Schauder expansions \cite{By18,HMOU}.
In two variables, the Faber-Schauder representation has also been used for optimal cubature on the unit square \cite{U14}.
The second representation is the orthogonal \emph{Haar decomposition} with its Littlewood-Paley characterization, in which we measure the approximation error.

\subsection{A piecewise constant sampling representation}\label{sec:pieces}

\begin{figure}
	\centering
	\includegraphics{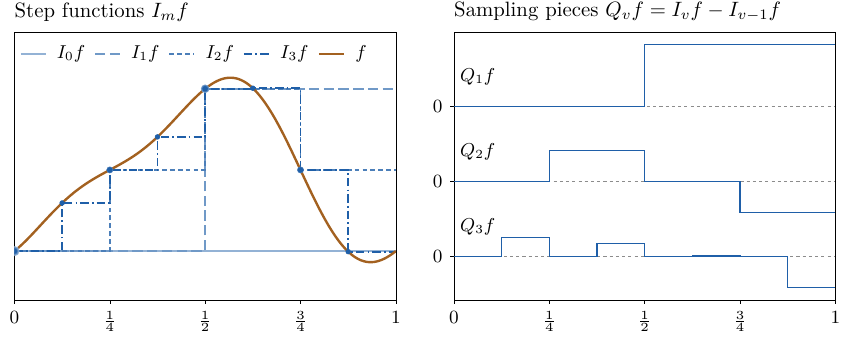}
	\caption{Hierarchical step-function approximation in 1D.
	On the left $I_mf$, $m=0,\dots,3$, through the values at left endpoints, on the right the sampling pieces $Q_vf=I_vf-I_{v-1}f$.}\label{fig:hier1d}
\end{figure}

We begin with the univariate case.
For $m\in\N_0$, let $D_{m,k}\coloneqq[k2^{-m},(k+1)2^{-m})$, $k=0,\dots,2^m-1$, be the dyadic intervals of length $2^{-m}$ in $\T$, and for $f \colon \T \to \mathbb C$ let
\begin{equation}
	I_mf\coloneqq\sum_{k=0}^{2^m-1}f\bigl(k2^{-m}\bigr) \mathds{1}_{D_{m,k}}
\end{equation}
be the step function that takes, on every $D_{m,k}$, the value of $f$ at its left endpoint, see Figure \ref{fig:hier1d}.
Let $I_{-1}\coloneqq0$ and $Q_v\coloneqq I_v-I_{v-1}$.
By telescoping, we get $\smash[t]{I_mf=\sum_{v=0}^{m}Q_vf}$.
If $f\in C(\T)$, then $I_mf\to f$ uniformly as $m\to\infty$, which implies $f=\sum_{v\ge0}Q_vf$.
For $v\ge1$, we have $Q_vf=\sum_{k=0}^{2^{v-1}-1}\bigl(f((2k+1)2^{-v})-f(k2^{1-v})\bigr)\mathds 1_{D_{v,2k+1}}$, see Figure~\ref{fig:hier1d}.
For $m\le m'$, each interval $D_{m,k}$ is a union of intervals
$D_{m',k'}$ and shares its left endpoint with the first of these.
Consequently, we get $I_m\circ I_{m'}=I_{\min\{m,m'\}}$, and hence
\begin{align}\label{eq:filter1}
	I_m \circ Q_v=\begin{cases}Q_v,&v\le m,\\0,&v>m.\end{cases}
\end{align}
Thus, $I_m$ acts as a filter: it keeps the sampling pieces up to level $m$ and removes the finer ones.

We now turn to the bivariate case.
For $\bm\in\N_0^2$ and $\mathbf 0\le\bk<2^{\bm}$ let $D_{\bm,\bk}\coloneqq D_{m_1,k_1}\times D_{m_2,k_2}$, and denote by  $\cD_\bm\coloneqq\{D_{\bm,\bk}:\ \mathbf 0\le\bk<2^{\bm}\}$ the set of dyadic rectangles in $\T^2$ of shape $\bm$.
Let $S_{\bm}$ be the space of functions which are constant on the rectangles in $\cD_\bm$.
We set $I_{\bm}\coloneqq I_{m_1}\otimes I_{m_2}$ and $Q_{\bv}\coloneqq Q_{v_1}\otimes Q_{v_2}$.
The function $f_{\bv}\coloneqq Q_{\bv}f\in S_{\bv}$ is the \emph{sampling piece} at \emph{sampling level} $\bv$.
For any $f \in C(\T^2)$, we obtain the decomposition
\begin{align}\label{eq:sampling-decomposition}
	f=\sum_{\bv\in\N_0^2}f_{\bv}
\end{align}
with uniform convergence of the rectangular partial sums $I_{\bm}f$.

The level-$N$ sparse-grid interpolant $I^{\SG}_Nf\coloneqq\sum_{\abs{\bv}_1\le N}Q_{\bv}f$ uses only the values of $f$ on the grid
\begin{equation}
	\mathcal G_N\coloneqq\bigl\{(k_12^{-v_1},k_22^{-v_2}):\ \abs{\bv}_1=N,\ \mathbf 0\le\bk<2^{\bv}\bigr\},
\end{equation}
see~\cite{BG}.
Sorting the points by the level $v$ at which their first coordinate appears gives the disjoint union
\begin{equation}
	\mathcal G_N=\Bigl(\bigl(\{0\}\times2^{-N}\Z\bigr)\cup\bigcup_{v=1}^N\bigl((2^{-v}+2^{1-v}\Z)\times2^{v-N}\Z\bigr)\Bigr)\cap[0,1)^2,
\end{equation}
and hence $\abs{\mathcal G_N}=2^N+\sum_{v=1}^N 2^{v-1}2^{N-v}=2^{N-1}(N+2)$.

For $\abs{\bm}_1=N$, \eqref{eq:filter1} in each variable gives $I_{\bm}I_N^{\SG}f=\sum_{\bv\le\bm}Q_{\bv}f=I_{\bm}f$.
Thus, $I_N^{\SG}f$ agrees with $f$ on every level-$N$ tensor grid, so $R_N^{\SG}f\coloneqq f-I_N^{\SG}f$ vanishes on $\mathcal G_N$.
Below, we bound the weighted square function of the sampling pieces.
In Section~\ref{sec:proof}, we use this bound to estimate the error of the correction in \eqref{eq:ANintro}.

\begin{prop}\label{prop:pieces}
	Let $1<p<\infty$ and $\max\{1/p,1/2\}<r<1$.
	Then for all $f\in\mathbf W^r_p$ it holds
	\begin{align}\label{eq:Sp}
		\Sp\coloneqq\biggl\|\Bigl(\sum_{\bv\in\N_0^2}2^{2r\abs{\bv}_1}\abs{f_{\bv}}^2\Bigr)^{1/2}\biggr\|_p\le C\,\norm f_{\mathbf W^r_p},
	\end{align}
	with $C$ depending only on $p$ and $r$.
	Moreover, $\sum_{\bv\in\N_0^2}f_{\bv}$ converges absolutely and uniformly, and hence \smash{$R^{\SG}_Nf=\sum_{\abs{\bv}_1>N}f_{\bv}$}.
\end{prop}

\begin{proof}
	By dominated convergence, $\sum_{\mathbf 0\le\bk\le\mathbf M}\delta_{\bk}f\to f$ in $\mathbf W^r_p$ as $\min(M_1,M_2)\to\infty$, hence uniformly by the Sobolev embedding.
	Since $Q_{\bv}$ is a signed sum of point evaluations, we get, following \cite[Prop.~3.4]{HMOU}, that
	\begin{equation}
		f_{\bv}=\sum_{\boldsymbol\ell\in\Z^2}Q_{\bv}\delta_{\bv+\boldsymbol\ell}f.
	\end{equation}
	For $\mathbf b\in(0,\infty)^2$, let $\mathcal T(\mathbf b)$ be the trigonometric polynomials on $\T^2$ with frequencies $\abs{n_i}\le b_i$, $i=1,2$.
	Choose $\max\{1/p,1/2\}<a<r$.
	The Peetre maximal function of $g\in C(\T^2)$ is
	\begin{equation}\label{eq:peetre-2d}
		P_{\mathbf b,a}g(\bx)\coloneqq\sup_{\by\in\R^2}
		\frac{|g(\by)|}{(1+b_1|x_1-y_1|)^a(1+b_2|x_2-y_2|)^a}.
	\end{equation}

	Fix $\bx$ and $\boldsymbol\ell$ with $\bk\coloneqq\bv+\boldsymbol\ell\in\N_0^2$, so that $g\coloneqq\delta_{\bk}f\in\mathcal T(2^{\bk})$ by \eqref{eq:fourier-blocks}.
	Then $Q_{\bv}g(\bx)$ is a signed sum of at most four values $g(\by)$ with $\abs{x_i-y_i}\le2^{1-v_i}$.
	In the coordinates $i\in e\coloneqq\{i:v_i\ge1,\ \ell_i\le0\}$, we write the difference as the integral of $\partial_ig$ over an interval of length $2^{-v_i}$.
	By \eqref{eq:peetre-2d} and Lemma~\ref{lem:peetre-derivative}, we get
	\begin{align}
		\abs{Q_{\bv}g(\bx)}
		\le4\prod_{i\in e}2^{-v_i}\,P_{2^{\bk},a}(\partial^eg)(\bx)\prod_{i=1}^2\bigl(1+2^{1+\ell_i}\bigr)^a
		\le C\,P_{2^{\bk},a}g(\bx)\prod_{i\in e}2^{\ell_i}\prod_{i=1}^2\max\{1,2^{a\ell_i}\}.
	\end{align}
	If $i\notin e$ and $\ell_i\le0$, then $v_i=0$ and hence $\ell_i=0$. Including the sampling weight thus gives
	\begin{align}
		2^{r|\bv|_1}|Q_{\bv}\delta_{\bv+\boldsymbol\ell}f(\bx)|\le C A_{\ell_1}A_{\ell_2}\,2^{r|\bv+\boldsymbol\ell|_1}P_{2^{\bv+\boldsymbol\ell},a}(\delta_{\bv+\boldsymbol\ell}f)(\bx),\qquad A_n\coloneqq\begin{cases}2^{(1-r)n},&n\le0,\\2^{-(r-a)n},&n>0.\end{cases}\label{eq:weighted-sampling-block}
	\end{align}
	Since $a<r<1$, we have $A\in\ell_1(\Z)$.
	Therefore, the triangle inequality in $L_p(\ell_2)$ and Corollary~\ref{cor:peetre-vector} with $q=2$ give
	\begin{equation}\label{eq:sampling-square-bound}
		\Sp\le C\sum_{\boldsymbol\ell\in\Z^2}A_{\ell_1}A_{\ell_2}\,\biggl\|\Bigl(\sum_{\bk}2^{2r\abs{\bk}_1}\abs{P_{2^{\bk},a}\delta_{\bk}f}^2\Bigr)^{1/2}\biggr\|_p
		\le C\,\norm f_{\mathbf W^r_p}.
	\end{equation}
	Finally, $f_{\bv}$ is constant on rectangles of area $2^{-|\bv|_1}$, so \eqref{eq:sampling-square-bound} gives $\lVert f_{\bv}\rVert_\infty\le 2^{|\bv|_1/p}\lVert f_{\bv}\rVert_p\le C2^{-(r-1/p)|\bv|_1}\lVert f\rVert_{\mathbf W^r_p}$.
	Since $r>1/p$, the series $\sum_{\bv}f_{\bv}$ converges absolutely and uniformly.
\end{proof}

\begin{rem}[Sampling characterizations]\label{rem:sampling}
	(i) The bound \eqref{eq:Sp} is a one-sided discrete Littlewood-Paley estimate for the piecewise constant sampling representation.
	Our sampling representation is the piecewise constant analogue of the Faber-Schauder representation of \cite{HMOU}, with $r<1$ in place of $r<2$.
	For sampling representations by B-spline quasi-interpolants of arbitrary order, we refer to \cite{Du11}.

	(ii) With smoother building blocks, such as piecewise linear interpolation and the Faber-Schauder system \cite{BG,HMOU}, a second difference replaces the first. The first-difference factor $2^{\ell_i}$ in the proof of \eqref{eq:weighted-sampling-block} becomes $2^{2\ell_i}$, and the range of the sampling estimate extends to $r<2$.
	For higher smoothness, Section~\ref{sec:trig} applies the Haar estimate at $s<1$ to the residual of trigonometric interpolation.
	At $r=2$, the authors of \cite{KNU25} bound the Faber-Schauder coefficients of functions in $H_{\mathrm{mix}}^2([0,1]^d)$ using a supremum over levels.

	(iii) One may also switch to Besov spaces of mixed smoothness (spaces with bounded mixed difference) $\mathbf B^r_{p,\theta}$.
	Similar sampling decompositions are available there under different smoothness conditions.
	The sampling recovery problem even makes sense for $r=1/p$ and $\theta\le1$, since the embedding into $C(\T^2)$ then still holds, although it is no longer compact, while the embedding into $L_p(\T^2)$ remains compact.
	First results are given in \cite[Thms.~6.1, 6.4, 6.6]{ByStUl23}, but the sharp orders are not known.
	Techniques similar to the ones developed here might close the gaps left in \cite{ByStUl23}.
\end{rem}

\subsection{The orthogonal Haar decomposition}\label{sec:haar}

We use a second piecewise constant decomposition, in which the point values of the sampling representation are replaced by means over the same dyadic intervals $D_{m,k}$.
For $m\in\N_0$, the averaging operator is given by
\begin{equation}
	E_mf\coloneqq\sum_{k=0}^{2^m-1}\biggl(2^m\int_{D_{m,k}}f(x)\,\diffd x\biggr)\mathds{1}_{D_{m,k}},\qquad f\in L_1(\T).
\end{equation}
With $E_{-1}\coloneqq0$ and $\Delta_u\coloneqq E_u-E_{u-1}$, we get $E_m=\sum_{u=0}^m\Delta_u$.
Further, let $h_{0,0}\coloneqq1$, and for $u\ge1$ and $0\le k<2^{u-1}$ let
\begin{equation}
	h_{u,k}\coloneqq2^{(u-1)/2}\bigl(\mathds{1}_{D_{u,2k+1}}-\mathds{1}_{D_{u,2k}}\bigr)
\end{equation}
be the $L_2$-normalized Haar function on $D_{u-1,k}$.
By definition, we have
\begin{equation}
	\Delta_uf= E_u f-E_{u-1} f = \sum_{k=0}^{2^{u-1}-1}\langle f,h_{u,k}\rangle h_{u,k}, \qquad u \geq 1,
\end{equation}
and $\Delta_0f=\langle f,h_{0,0}\rangle h_{0,0}$, so $\Delta_u$ is the orthogonal projection in $L_2(\T)$ onto the span of the level-$u$ Haar functions.
For $u\ge1$, the mean on a level-$(u-1)$ interval is the average of its two half-interval means, so $\abs{\Delta_ug}\le E_{u-1}\abs g$, and $\abs{\Delta_0g}\le E_0\abs g$.
In particular, we get $\norm{\Delta_uf}_\infty\le\norm f_\infty$ for $u\in\N_0$.
Since $E_{u-1}\abs g(x)$ and $E_0\abs g(x)$ are means of $\abs g$ over intervals containing $x$, this gives
\begin{equation}\label{eq:haar-pointwise}
	\abs{\Delta_ug(x)}\le\cM g(x),\qquad u\in\N_0,
\end{equation}
where $\cM$ is the univariate Hardy--Littlewood maximal operator on the periodic extension.

We now discuss the bivariate case.
Let $E_{\bm}\coloneqq E_{m_1}\otimes E_{m_2}$ and $\Delta_{\bu}\coloneqq\Delta_{u_1}\otimes\Delta_{u_2}$.
We call the index $\bu$ of $\Delta_{\bu}$ a \emph{Haar level}, in contrast to the sampling level $\bv$ of $f_{\bv}$.
On $L_2(\T^2)$, the projections $\Delta_{\bu}$ are pairwise orthogonal and satisfy $\sum_{\bu\le\bm}\Delta_{\bu}=E_{\bm}$ and $\sum_{\bu\in\N_0^2}\Delta_{\bu}=\Id$.
For $U\subset\N_0^2$, we write $\Delta_U\coloneqq\sum_{\bu\in U}\Delta_{\bu}$, namely the orthogonal projection onto the Haar components with levels in $U$.
The series converge strongly on $L_2(\T^2)$.
For a box $U=U^1\times U^2$ of nonempty finite integer intervals, we have $\Delta_U=\bigotimes_{i=1}^2(E_{\max U^i}-E_{\min U^i-1})$.
If $U\subset\{\bu:\bu\le\bm\}$, then $\Delta_UE_{\bm}=\Delta_U$, i.e., the means on the dyadic rectangles of shape $\bm$ determine the Haar components at levels in $U$.
Moreover, applying the univariate norm bound in both coordinates gives $\norm{\Delta_{\bu}f}_\infty\le\norm f_\infty$.

The Haar analogue of Proposition~\ref{prop:pieces} follows by estimating averages of Fourier blocks.
Recall that $\mathbf W^0_p\coloneqq L_p$ in the sense of equivalent norms. 

\begin{prop}\label{prop:haar}
	Let $1<p<\infty$ and $0\le r<1$.
	Then for all $f\in\mathbf W^r_p$ it holds
	\begin{align}\label{eq:haar-square}
		\biggl\|\Bigl(\sum_{\bu\in\N_0^2}2^{2r\abs{\bu}_1}\abs{\Delta_{\bu}f}^2\Bigr)^{1/2}\biggr\|_p\le C\,\norm f_{\mathbf W^r_p},
	\end{align}
	with $C$ depending only on $p$ and $r$.
	For $r=0$, also the reverse inequality holds, that is,
	\begin{align}\label{eq:haarlp}
		c_p^{-1}\norm g_p\le\Biggl\|\biggl(\sum_{\bu \in \N_0^2}\abs{\Delta_{\bu}g}^2\biggr)^{1/2}\Biggr\|_p\le c_p\norm g_p ,\qquad g\in L_p(\T^2).
	\end{align}
\end{prop}

\begin{proof}
	For $r=0$, \eqref{eq:haarlp} is the Littlewood-Paley characterization of $L_p$ by the tensor Haar system, see \cite[Thm.~6.4]{SUV}, and also \cite{Tr10,GSU23}.
	Now, let $0<r<1$.
	Since $\Delta_{\bu}$ is bounded on $L_p$ and $\sum_{\bk}\delta_{\bk}f\to f$ in $L_p$, we have $\Delta_{\bu}f=\sum_{\boldsymbol\ell\in\Z^2}\Delta_{\bu}\delta_{\bu+\boldsymbol\ell}f$.
	Let $u\in\N_0$ and $\ell\in\Z$ with $u+\ell\ge0$, and let $h$ be a univariate trigonometric polynomial of bandwidth $2^{u+\ell}$.
	Then, it holds
	\begin{equation}\label{eq:haar-band}
		\abs{\Delta_uh}\le C\,2^{\min\{0,\ell\}}\cM h.
	\end{equation}
	For $\ell\ge0$, this is \eqref{eq:haar-pointwise}, and for $u=0$ we have $\ell\ge0$.
	For $u\ge1$ and $\ell<0$, let $D$ be the dyadic interval of level $u-1$ containing $x$.
	Then $\Delta_uh(x)$ is a difference of two means of $h$ over subintervals of $D$, and $\abs D=2^{1-u}$ gives $2^{u+\ell}\abs{z-x}\le2$ for $z\in D$.
	By the mean value theorem, the univariate version of the Peetre maximal function \eqref{eq:peetre-2d} with $a=1$, and Lemma~\ref{lem:peetre-derivative}, we get
	\begin{equation*}
		\abs{\Delta_uh(x)}\le2^{1-u}\sup_{z\in D}\abs{h'(z)}\le3\cdot2^{1-u}P_{2^{u+\ell},1}(h')(x)\le C\,2^{\ell}P_{2^{u+\ell},1}h(x),
	\end{equation*}
	and Lemma~\ref{lem:peetre} with $a=\sigma=1$ gives \eqref{eq:haar-band}.

	Write $\cM_i$ for the Hardy--Littlewood maximal operator in coordinate $i$.
	For $\bk=\bu+\boldsymbol\ell\in\N_0^2$, the function $\delta_{\bk}f$ has bandwidth $2^{u_i+\ell_i}$ in coordinate $i$. We apply \eqref{eq:haar-band} in coordinate $1$ to the coordinate-$2$ difference of $\delta_{\bk}f$, whose first-coordinate bandwidth is unchanged.
	Then, the bound in coordinate $2$ inside $\cM_1$, together with the Haar weight, gives
	\begin{align}
		2^{r\abs{\bu}_1}\abs{\Delta_{\bu}\delta_{\bk}f}\le C B_{\ell_1}B_{\ell_2}\,2^{r\abs{\bk}_1}\cM_1\cM_2(\delta_{\bk}f),\qquad B_n\coloneqq\begin{cases}2^{(1-r)n},&n\le0,\\2^{-rn},&n>0.\end{cases}
	\end{align}
	Finally, the triangle inequality in $L_p(\ell_2)$ and two applications of Lemma~\ref{lem:fefferman-stein} with $q=2$ give \eqref{eq:haar-square}, since $B\in\ell_1(\Z)$ for $0<r<1$.
\end{proof}

For $f$ as in Proposition~\ref{prop:pieces}, we have $f_{\bv}\in S_{\bv}$ and hence $f_{\bv}=E_{\bv}f_{\bv}=\sum_{\bu\le\bv}\Delta_{\bu}f_{\bv}$.
Applying this expansion to the sparse-grid residual gives
\begin{align}\label{eq:pairs}
	R^{\SG}_Nf=\sum_{\abs{\bv}_1>N}f_{\bv}=\sum_{(\bu,\,\bv)\in\Pi_N}\Delta_{\bu}f_{\bv},\qquad\Pi_N\coloneqq\bigl\{(\bu,\bv):\bu\le\bv,\ \abs{\bv}_1>N\bigr\}.
\end{align}
For $\Phi\subset\Pi_N$, we consider the subsum $R_{\Phi}f\coloneqq\sum_{(\bu,\bv)\in\Phi}\Delta_{\bu}f_{\bv}$.
By the proof of Proposition~\ref{prop:pieces}, it holds $\norm{f_{\bv}}_\infty\le \smash{C2^{-(r-1/p)\abs{\bv}_1}\norm f_{\mathbf W^r_p}}$.
Since $\norm{\Delta_{\bu}f_{\bv}}_\infty\le\norm{f_{\bv}}_\infty$ and there are at most $(\abs{\bv}_1+1)^2$ Haar levels $\bu\le\bv$, the series defining $R_{\Phi}f$ converges absolutely and uniformly.
By orthogonality, the correction in \eqref{eq:PNintro} is $P_NR^{\SG}_Nf=\sum_{(\bu,\bv)\in\Pi_N,\,\abs{\bu}_1\le N}\Delta_{\bu}f_{\bv}$.
The next lemma bounds the error of the resulting Haar approximation.

\begin{lem}\label{lem:projection}
	Let $P_N\coloneqq\smash[b]{\sum_{\abs{\bu}_1\le N}\Delta_{\bu}}$ be the Haar projection onto the hyperbolic cross of level $N$.
	Then, for $1<p<\infty$, $0\le r<1$ and $f\in\mathbf W^r_p$, it holds $\norm{f-P_Nf}_p\le C2^{-rN}\norm f_{\mathbf W^r_p}$.
\end{lem}

\begin{proof}
	By orthogonality, $\Delta_{\bu}(f-P_Nf)$ is zero for $\abs{\bu}_1\le N$ and equals $\Delta_{\bu}f$ for $\abs{\bu}_1>N$.
	By the lower bound in \eqref{eq:haarlp}, we obtain
	\begin{equation}
		\norm{f-P_Nf}_p\le c_p\biggl\|\Bigl(\sum_{\abs{\bu}_1>N}\abs{\Delta_{\bu}f}^2\Bigr)^{1/2}\biggr\|_p\le c_p2^{-rN}\biggl\|\Bigl(\sum_{\bu}2^{2r\abs{\bu}_1}\abs{\Delta_{\bu}f}^2\Bigr)^{1/2}\biggr\|_p.
	\end{equation}
	Moreover, Proposition~\ref{prop:haar} bounds the last square-function norm by $C\norm f_{\mathbf W^r_p}$.
\end{proof}

The Haar expansion of $f_{\bv}$ above shows that $P_N$ fixes each piece with $\abs{\bv}_1\le N$.
Thus, we get $P_NI_N^{\SG}f=I_N^{\SG}f$, which in turn gives \eqref{eq:PNintro}.

\begin{rem}[Extension beyond 2D]\label{rem:d-variables}
The proofs of Propositions~\ref{prop:pieces} and~\ref{prop:haar} and of Lemma~\ref{lem:projection} carry over to $d$ variables, since all estimates factor over the coordinates and Appendix~\ref{sec:appendix} is stated on $\T^d$.
In the proof of Proposition~\ref{prop:pieces}, $Q_{\bv}g(\bx)$ is a signed sum of at most $2^d$ values $g(\by)$ with $\abs{x_i-y_i}\le2^{1-v_i}$.
With $e$ as there, Lemma~\ref{lem:peetre-derivative} gives each coordinate the factor $A_{\ell_i}$ from \eqref{eq:weighted-sampling-block}, that is,
\begin{equation*}
	2^{r\abs{\bv}_1}\abs{Q_{\bv}\delta_{\bk}f(\bx)}\le C\prod_{i=1}^dA_{\ell_i}\,2^{r\abs{\bk}_1}P_{2^{\bk},a}(\delta_{\bk}f)(\bx),\qquad\bk=\bv+\boldsymbol\ell\in\N_0^d.
\end{equation*}
Summing over $\boldsymbol\ell\in\Z^d$ costs the factor $\norm A_{\ell_1}^d$, and Corollary~\ref{cor:peetre-vector} gives \eqref{eq:Sp}, while the sup-norm bound and the uniform convergence follow as before.
In the proof of Proposition~\ref{prop:haar}, let $\Delta^{(i)}_u$ denote $\Delta_u$ acting in $x_i$.
For $i=1,\dots,d$, we apply \eqref{eq:haar-band} in $x_i$ to $\Delta^{(i+1)}_{u_{i+1}}\cdots\Delta^{(d)}_{u_d}\delta_{\bk}f$, which has bandwidth $2^{u_i+\ell_i}$ in $x_i$, inside $\cM_1\cdots\cM_{i-1}$.
This gives
\begin{equation*}
	2^{r\abs{\bu}_1}\abs{\Delta_{\bu}\delta_{\bk}f}\le C\prod_{i=1}^dB_{\ell_i}\,2^{r\abs{\bk}_1}\cM_1\cdots\cM_d(\delta_{\bk}f),\qquad\bk=\bu+\boldsymbol\ell\in\N_0^d,
\end{equation*}
and $d$ applications of Lemma~\ref{lem:fefferman-stein} conclude as before.
Finally, \eqref{eq:haarlp} on $\T^d$ follows from its version on $\R^d$ \cite[Thm.~6.4]{SUV}, applied to $g$ extended by zero, since the Haar functions of levels $\bu\in\N_0^d$ are supported in dyadic cubes of side length at most $1$, each lying in $[0,1)^d$ or in its complement.
\end{rem}

	\section{Net-corrected sparse grids for sampling recovery}\label{sec:whitney}

In this section, we construct the \emph{Haar sampling algorithm} $A_N$ with error $\lVert f-A_Nf\rVert_p\le C_{p,r}2^{-rN}\smash[b]{\lVert f\rVert_{\mathbf W^r_p}}$ for $1<p<\infty$ and $\max\{1/p,1/2\}<r<1$, see Theorem~\ref{thm:main}.
As explained in the introduction, $A_N$ approximates the Haar projection $P_Nf$ from function values.
In the proof, we do not use Lemma~\ref{lem:projection}.
Instead, we partition the full set $\Pi_N$ in \eqref{eq:pairs} into far pairs, which we partition further, and near pairs, which we estimate directly,
\begin{equation*}
	\Pi_N=\Pi_{\mathrm{far}}\mathbin{\dot{\cup}}\Pi_{\mathrm{near}}.
\end{equation*}
Both sets are defined in \eqref{eq:far-near} in Section~\ref{sec:corrected}.
The far pairs are split into blocks $\gamma$, each with a common rectangle shape $\bm_\gamma$.
By Lemma~\ref{lem:near}, every far pair satisfies $\abs{\bu}_1\le N$, so the Haar tail $\abs{\bu}_1>N$ is part of the near pairs.
With exact rectangle means, the correction is $R_{\Pi_{\mathrm{far}}}f$, so \eqref{eq:pairs} gives
\begin{align}\label{eq:ideal}
	f-\bigl(I^{\SG}_Nf+R_{\Pi_{\mathrm{far}}}f\bigr)=R_{\Pi_{\mathrm{near}}}f.
\end{align}
Lemmas~\ref{lem:near} and~\ref{lem:schur}, together with \eqref{eq:Sp}, give the target error bound.
To compute the block corrections from samples, we replace the rectangle means by Hammersley averages.

\subsection{Means over dyadic rectangles by quasi-Monte Carlo}\label{sec:quad}

\begin{figure}[!ht]
	\centering
	\includegraphics[width=.9\linewidth]{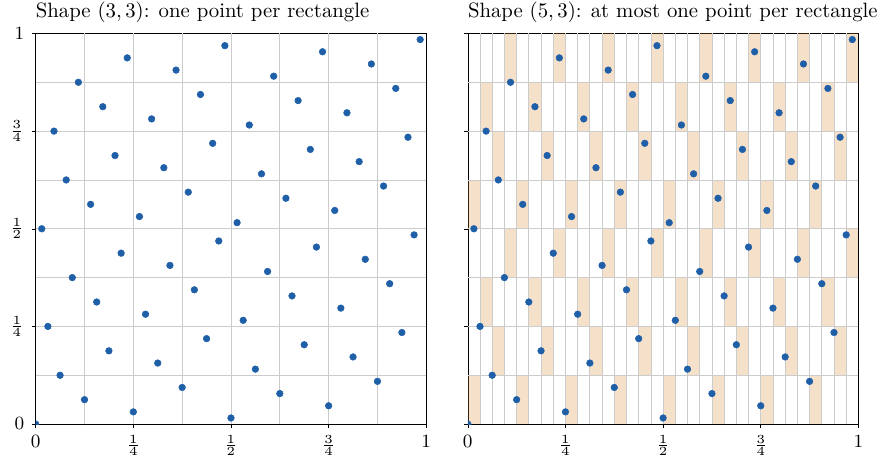}
	\caption{The Hammersley set with $2^6$ points.
	It has exactly one point in every dyadic rectangle of area $2^{-6}$ (left), so it integrates every step function on such rectangles exactly.
	Every finer dyadic rectangle contains at most one point (right).}\label{fig:net}
\end{figure}

We begin with the quadrature estimate, which determines the requirements for the blocks constructed in Sections~\ref{sec:tiles} and~\ref{sec:corrected}.
For $i=\smash[b]{\sum_{k\ge0}b_k2^k}\in\N_0$ with binary digits $b_k\in\{0,1\}$, let $\phi(i)\coloneqq\sum_{k\ge0}b_k2^{-k-1}$ be the van der Corput radical inverse in base $2$, which mirrors the binary digits of $i$ at the binary point.
For $n\in\N_0$, the Hammersley set with $2^n$ points is
\begin{equation}
	\mathcal P_n\coloneqq\bigl\{(i2^{-n},\phi(i)):\ 0\le i<2^n\bigr\}\subset[0,1)^2,
\end{equation}
see \cite[Sect.~3.4]{DP} and \cite{Hi10}.
A dyadic rectangle of shape $\bm$ fixes the first $m_1$ and the last $m_2$ bits in the $n$-bit expansion of $i$, so for $D\in\cD_{\bm}$ it holds
\begin{equation}
	\abs{\mathcal P_n\cap D}=2^{n-\abs{\bm}_1}\quad\text{if }\abs{\bm}_1\le n,\qquad\abs{\mathcal P_n\cap D}\le1\quad\text{if }\abs{\bm}_1>n.
\end{equation}
In local coordinates, keeping the first $n-\abs{\bm}_1$ bits of each coordinate gives $\mathcal P_{n-\abs{\bm}_1}$.
This lets us obtain the local nets from a single Hammersley set (Remark~\ref{rem:net-reuse}).
Figure~\ref{fig:net} illustrates the point counts at and beyond total level $n$.
In particular, $\mathcal P_n$ is a $(0,n,2)$-net in base $2$, see \cite{DP}.

For a dyadic rectangle $D \subset \T^2$, let $\varphi_D$ map $[0,1)^2$ affinely onto $D$.
For $\bm\in\N_0^2$, $n\in\N_0$ and a bounded measurable function $g\colon\T^2\to\mathbb C$, define $\tE_{\bm,n}g\in S_\bm$ by
\begin{align}\label{eq:tE}
	\tE_{\bm,n}\,g\coloneqq\sum_{D\in\cD_{\bm}}\biggl(2^{-n}\sum_{\by\in \mathcal P_n}g(\varphi_D(\by))\biggr)\mathds{1}_D .
\end{align}
This operator replaces the means of $g$ on the rectangles in $\cD_{\bm}$, i.e.\ the values of $E_{\bm}g$, by net averages and uses $2^{\abs{\bm}_1+n}$ values of $g$.

\FloatBarrier
\begin{prop}\label{prop:quad}
	Let $\bm\le\bv$ and $g\in S_{\bv}$.
	If $\abs{\bv}_1\le\abs{\bm}_1+n$, then $(\tE_{\bm,n}-E_{\bm})g=0$.
	Otherwise, for $1\le\sigma<\infty$, it holds
	\begin{equation}\label{eq:quadrature-bound}
	 \abs{(\tE_{\bm,n}-E_{\bm})g}
	 \le2\cdot2^{(\abs{\bv}_1-\abs{\bm}_1-n)/\sigma}(E_{\bm}\abs g^\sigma)^{1/\sigma}.
	\end{equation}
\end{prop}

\begin{proof}
	Fix $D\in\cD_{\bm}$ and put $q=\abs{\bv}_1-\abs{\bm}_1$.
	By the Hammersley count, each descendant of $D$ of total level $|\bm|_1+n$ has net mass $2^{-n}$.
	If $q\le n$, subdivision gives each descendant of shape $\bv$ its exact mass $2^{-q}$.
	If $q>n$, each such descendant lies in a level-$(|\bm|_1+n)$ descendant and has net mass at most $2^{-n}$.
	Since its relative volume in $D$ is $2^{-q}$ and $g$ is constant there, $\tE_{\bm,n}\abs g^\sigma\le2^{q-n}E_{\bm}\abs g^\sigma$ on $D$.
	The triangle inequality and Jensen's inequality then give
	\begin{equation}
	 \abs{(\tE_{\bm,n}-E_{\bm})g}
	 \le (2^{(q-n)/\sigma}+1)(E_{\bm}\abs g^\sigma)^{1/\sigma}.
	\end{equation}
	Since $q>n$, this finally gives \eqref{eq:quadrature-bound}.
\end{proof}

\subsection{Whitney tiles}\label{sec:tiles}

\begin{figure}[ht]
	\centering
	\includegraphics{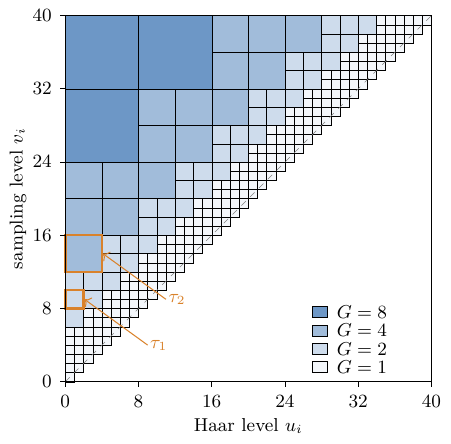}
	\caption{Whitney tiles in one coordinate, coloured by their length. The outlined tiles contain $(1,8)$ and $(2,12)$ and have lengths $2$ and $4$, respectively.}\label{fig:tiles}
\end{figure}

The bounds $\bu\le\bm_\gamma\le\bv$ let us recover the Haar components from the same rectangle means to which we apply \eqref{eq:quadrature-bound}.
To choose a common level in a tiled coordinate, we decompose the set $\{(m,n)\in\N_0^2:m\le n\}$ of pairs of a Haar level $m$ and a sampling level $n$ into products $J\times I$ of dyadic intervals whose length is comparable to the distance $1+n-m$ from the diagonal.
This is a Whitney decomposition relative to the diagonal, see Figure~\ref{fig:tiles}.

For integers $0\le m\le n$, let $j^*_{m,n}$ be the largest $j\in\N_0$ with $\lfloor n/2^j\rfloor-\lfloor m/2^j\rfloor\ge3$, or $0$ if $n-m<3$.
Based on the length $G_{m,n}\coloneqq\smash[t]{2^{j^*_{m,n}}}$, put $\mu\coloneqq\lfloor m/G_{m,n}\rfloor$ and $\nu\coloneqq\lfloor n/G_{m,n}\rfloor$.
The \emph{tile} of $(m,n)$ is the pair of dyadic intervals $J$ and $I$ of length $G_{m,n}$ containing $m$ and $n$, respectively, given by
\begin{equation}
	J\coloneqq\{\mu G_{m,n},\dots,(\mu+1)G_{m,n}-1\},\qquad I\coloneqq\{\nu G_{m,n},\dots,(\nu+1)G_{m,n}-1\}.
\end{equation}

\begin{lem}\label{lem:tiles}
	\begin{itemize}
		\divide\itemsep by 2\relax
		\divide\parsep by 2\relax
		\item[(a)] The sets $J\times I$ of all tiles partition $\{(m,n)\in\N_0^2:m\le n\}$.
		\item[(b)] For a tile of length $G$ containing $(m,n)$, we have $2(G-1)\le n-m\le6G-1$ and $\max J\le\min I$.
		\item[(c)] Every dyadic interval of levels occurs as $I$ in at most $6$ tiles and as $J$ in at most $6$ tiles.
		\item[(d)] For every $W\in\{2^j:j\in\N\}$, it holds $G_{m,n}\ge W$ if and only if
		\begin{equation}\label{eq:pivot-separation}
			\lfloor m/W\rfloor+3\le\lfloor n/W\rfloor.
		\end{equation}
		In particular, $G_{m,n}$ is nonincreasing in $m$ and nondecreasing in $n$.
	\end{itemize}
\end{lem}

\begin{proof}
	\emph{(a)} Every pair $(m,n)$ with $m\le n$ lies in its assigned tile. At $G=1$ the tile is a singleton.
	For $G>1$, the gap $\nu-\mu\ge3$ places $J$ strictly before $I$.
	By dyadic nesting, all pairs in $J\times I$ have the same indices as $(m,n)$ at length $G$ and at every coarser scale, so they select the same length and the same tile.
	Two tiles with a common pair must therefore coincide.
	
	\emph{(b)} At length $2G$, the separation condition fails, so $\lfloor\nu/2\rfloor-\lfloor\mu/2\rfloor\le2$ and hence $0\le\nu-\mu\le5$.
	The interval endpoints give $n-m\le(\nu-\mu+1)G-1\le6G-1$.
	For $G>1$ they also give $n-m\ge(\nu-\mu-1)G+1\ge2(G-1)$.
	At unit length the lower bound follows from $m\le n$.
	In both cases, we get $\max J\le\min I$.
	
	\emph{(c)} Fix either interval. Each value of $\nu-\mu$ gives at most one partner, with at most three possible values for $G>1$ and at most six for $G=1$.
	
	\emph{(d)} Put $g_j\coloneqq\lfloor n/2^j\rfloor-\lfloor m/2^j\rfloor$.
	Since $\lfloor x/2\rfloor-\lfloor y/2\rfloor\le x-y$ for integers $x\ge y$, we get $g_{j+1}\le g_j$.
	Hence, $\{j\in\N_0:g_j\ge3\}=\{0,\dots,j^*_{m,n}\}$ if $n-m\ge3$, and it is empty otherwise, which gives \eqref{eq:pivot-separation}.
	Since $g_j$ is nonincreasing in $m$ and nondecreasing in $n$, so is $G_{m,n}$.
\end{proof}

\subsection{Partition into near and far pairs}\label{sec:corrected}

For $(\bu,\bv)\in\Pi_N$, let $G_1$ and $G_2$ be the lengths of the tiles of $(u_1,v_1)$ and $(u_2,v_2)$.
The pivot of the pair is $k=1$ if $G_1\ge G_2$, and $k=2$ otherwise.
For the other coordinate $i$, let $(J,I)$ be the tile of $(u_i,v_i)$, and put
\begin{equation*}
	G\coloneqq G_i,\qquad c=c(u_i,v_i)\coloneqq\max I,\qquad c'=c'(u_i,v_i)\coloneqq\max J,\qquad b\coloneqq N-c.
\end{equation*}
We split $\Pi_N$ into the far and near pairs
\begin{equation}\label{eq:far-near}
	\Pi_{\mathrm{far}}\coloneqq\bigl\{(\bu,\bv)\in\Pi_N:\ u_k+c(u_i,v_i)\le N\bigr\},\qquad
	\Pi_{\mathrm{near}}\coloneqq\Pi_N\setminus\Pi_{\mathrm{far}}.
\end{equation}
The far pairs lie on the hyperbolic cross, and the near pairs have a small level gap relative to the excess $\abs{\bv}_1-N$ of the sampling level.

\begin{lem}\label{lem:near}
The far and near pairs satisfy
\begin{align}
	\Pi_{\mathrm{far}}&\subset\bigl\{(\bu,\bv)\in\Pi_N:\ \abs{\bu}_1\le N\bigr\},\nonumber\\
	\Pi_{\mathrm{near}}&\subset\Lambda_N\coloneqq\bigl\{(\bu,\bv)\in\Pi_N:\ \abs{\bv-\bu}_1\le12(\abs{\bv}_1-N)\bigr\}.\label{eq:Lambda}
\end{align}
\end{lem}

\begin{proof}
For a far pair, Lemma~\ref{lem:tiles}(b) gives $u_i\le c'\le c$, so $\abs{\bu}_1\le b+c=N$.

For a near pair, let $D$ be its maximal tile length and put $\ell=\abs{\bv}_1-N$.
The other tile has length at most $D$, so $c-v_i\le D-1$, while Lemma~\ref{lem:tiles}(b) gives $v_k-u_k\ge2(D-1)$.
Since the pair is near, it holds
\begin{equation}
 -1\ge b-u_k=(v_k-u_k)-(c-v_i)-\ell\ge D-1-\ell.
\end{equation}
Hence, we get $D\le\ell$, and Lemma~\ref{lem:tiles}(b) gives $\abs{\bv-\bu}_1\le2(6D-1)<12\ell$.
\end{proof}

For a far pair, the shape $\bm$ with $m_k=b$ and $m_i=c'$ depends only on the pivot and the tile, and satisfies $\bu\le\bm\le\bv$ (Lemma~\ref{lem:block}(a)).
We therefore group the far pairs by pivot and tile, and split each group into at most four product sets.

For a pivot $k$ and a tile $(J,I)$ of length $G$ in the other coordinate $i$, we define $c=\max I$, $c'=\max J$ and $b=N-c$ as above, which depend only on the tile, and put $W=G$ for $k=1$ and $W=2G$ for $k=2$.
Since tile lengths are powers of two, we have $G_2>G_1$ if and only if $G_2\ge2G_1$, so a pair with tile $(J,I)$ in coordinate $i$ has pivot $k$ if and only if $G_k\ge W$.
For $u_k\in\{0,\dots,b\}$, let $s(u_k)\coloneqq\min\{v_k>b:\ G_{u_k,v_k}\ge W\}$ be the smallest sampling level in the pivot coordinate from which $k$ is the pivot.
By Lemma~\ref{lem:tiles}(d), $G_{u_k,v_k}$ is nondecreasing in $v_k$, so for $u_k\le b<v_k$ we get
\begin{equation}\label{eq:pivot-s}
 k \text{ is the pivot of } (\bu,\bv) \iff v_k\ge s(u_k).
\end{equation}

\begin{defi}[Construction of $\Gamma_N$]\label{def:blocks}
Fix a pivot $k$ and a tile $(J,I)$ in the other coordinate $i$ with $b\ge0$.
For each value $s_\gamma$ of $s(u_k)$, the block $\gamma=(U_\gamma,V_\gamma,\bm_\gamma,k_\gamma)\in\Gamma_N$ is given by $k_\gamma=k$, $(\bm_\gamma)_k=b$, $(\bm_\gamma)_i=c'$, $U_\gamma=U^1\times U^2$ and $V_\gamma=V^1\times V^2$ with
\begin{equation}\label{eq:Uk}
 U^k=\{u_k\in\{0,\dots,b\}:s(u_k)=s_\gamma\},\quad V^k=\{v_k\in\N_0:v_k\ge s_\gamma\},\quad U^i=J,\quad V^i=I.
\end{equation}
We call $G_\gamma=G$ the tile length of $\gamma$.
\end{defi}

By Lemma~\ref{lem:tiles}(d), $s(u_k)$ is nondecreasing in $u_k$, so every $U^k$ is an interval.
Moreover, $s(u_k)=b+1$ for $W=1$, and \eqref{eq:pivot-separation} gives $s(u_k)=\max\{b+1,W(\lfloor u_k/W\rfloor+3)\}$ for $W>1$.
Hence, the values $s_\gamma$ lie among $b+1$ and the first three multiples of $W$ above $b$, so there are at most four of them.

\begin{figure}[ht]
	\centering
	\includegraphics[width=.9\linewidth]{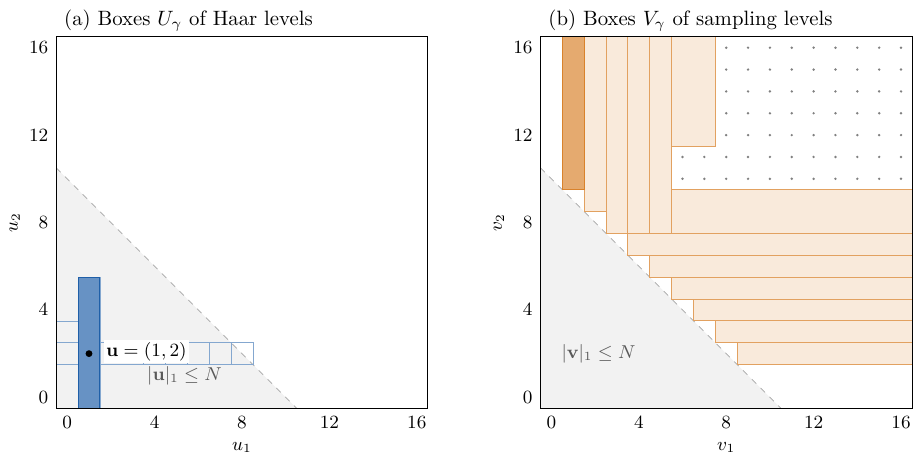}
	\caption{The partition for $\bu=(1,2)$ at $N=10$.
	(a) The boxes $U_\gamma$ that contain $\bu$.
	(b) The matching boxes $V_\gamma$, with the near pairs shown as grey points.
	For fixed $\bu$, the boxes $V_\gamma$ are disjoint and cover the far pairs.
	The darker boxes belong to the first block of the example, with tile $J=I=\{1\}$ in coordinate $1$ and pivot $2$.
	Boxes reaching the right or top edge in (b) continue beyond the frame.}\label{fig:disjoint_cover}
\end{figure}

\begin{exa}
Let $N=10$, $k=2$ and $J=I=\{1\}$, so that $b=9$ and $W=2$. Then $s(u_2)=\max\{10,2(\lfloor u_2/2\rfloor+3)\}$, and \eqref{eq:Uk} gives three elements of $\Gamma_N$ with
\begin{equation}
 U^2=\{0,\dots,5\},\ \{6,7\},\ \{8,9\}\quad\text{and}\quad V^2=\{10,11,\dots\},\ \{12,13,\dots\},\ \{14,15,\dots\}.
\end{equation}
The first of them contains the Haar level $\bu=(1,2)$ and is shown darker in Figure~\ref{fig:disjoint_cover}, which shows how the blocks fit together for a fixed Haar level.
\end{exa}

\begin{lem}\label{lem:block}
\begin{itemize}
\divide\itemsep by 2\relax
\divide\parsep by 2\relax
\item[(a)] The sets $\Phi_\gamma=(U_\gamma\times V_\gamma)\cap\Pi_N$ partition $\Pi_{\mathrm{far}}$.
For every block $\gamma=(U_\gamma,V_\gamma,\bm_\gamma,k_\gamma)$, we have $\bu\le\bm_\gamma\le\bv$ for $\bu\in U_\gamma$, $\bv\in V_\gamma$, and $\abs{\bm_\gamma}_1\le N$.
\item[(b)] A sampling shell $\abs{\bv}_1=N+\ell$ meets $V_\gamma$ in at most $G_\gamma$ levels.
\item[(c)] For fixed $k\in\{1,2\}$ and $G$, there are at most $24(N+1)/G$ blocks $\gamma$ with $k_\gamma=k$ and $G_\gamma=G$. Each Haar level or sampling level belongs to at most $24$ boxes of these blocks.
\end{itemize}
\end{lem}

\begin{proof}
\emph{(a)} Let $(\bu,\bv)\in\Phi_\gamma$ for a block with pivot $k$, tile $(J,I)$ in coordinate $i$ and value $s_\gamma$.
Then $(J,I)$ is the tile of $(u_i,v_i)$ by Lemma~\ref{lem:tiles}(a), and $u_k\le b<s_\gamma=s(u_k)\le v_k$.
By \eqref{eq:pivot-s}, the pair has pivot $k$, and hence it is far.
Conversely, a far pair with pivot $k$ has $u_k\le b<v_k$, since $v_i\le c$ and $\abs{\bv}_1>N$.
By \eqref{eq:pivot-s}, it lies in $\Phi_\gamma$ for the block with its pivot and tile and with $s_\gamma=s(u_k)$, and in no other block, since the sets $U^k$ for fixed pivot and tile are disjoint.
For $\bu\in U_\gamma$ and $\bv\in V_\gamma$, we have $u_k\le b<v_k$ and $u_i\le c'\le v_i$, the latter by Lemma~\ref{lem:tiles}(b).
Moreover, it holds $\abs{\bm_\gamma}_1=b+c'\le b+c=N$.

\emph{(b)} On a fixed shell, it holds $v_k=N+\ell-v_i$, and $v_i$ ranges over the $G_\gamma$ levels in $I$.

\emph{(c)} For each pivot and tile, there are at most four blocks, one for each value of $s(u_k)$.
Since $c\le N$, there are at most $(N+1)/G$ sampling intervals $I$, each with at most six partners by Lemma~\ref{lem:tiles}(c), which gives at most $24(N+1)/G$ blocks.
A given Haar level fixes $J$ in the tiled coordinate, hence at most six tiles, and lies in at most one set $U^k$ for each of them.
A given sampling level fixes $I$, hence at most six tiles with at most four blocks each, so it belongs to at most $24$ boxes.
\end{proof}

	\subsection{The Haar sampling algorithm and its node count}\label{sec:algorithm-sample-complexity}

For a block $\gamma$, the sampling filter is
\begin{align}\label{eq:QV}
 Q_{V_\gamma}=\bigotimes_{j=1}^2\bigl(I_{\max V^j}-I_{\min V^j-1}\bigr),
\end{align}
where the $I_v$ are the interpolation operators from Section~\ref{sec:pieces} and $I_\infty\coloneqq\Id$.
Thus, the factor is $I_{\max I}-I_{\min I-1}$ in the tiled coordinate and $\Id-I_{s_\gamma-1}$ in the pivot coordinate.
Its stencil uses at most four values.
By \eqref{eq:filter1}, applying the filter to a rectangular partial sum in \eqref{eq:sampling-decomposition} keeps only the sampling levels in $V_\gamma$.
Moreover, the filter is bounded in the sup norm, so we may pass to the uniform limit.
Subtracting $Q_{V_\gamma}I_N^{\SG}f$ removes the terms with $\abs{\bv}_1\le N$.
Together with $\Delta_{U_\gamma}E_{\bm_\gamma}=\Delta_{U_\gamma}$ from the block shape bound, this gives
\begin{align}\label{eq:exactblock}
 Q_{V_\gamma}R^{\SG}_Nf&=\sum_{\bv\in V_\gamma,\,\abs{\bv}_1>N} f_{\bv},&
 \Delta_{U_\gamma}E_{\bm_\gamma}Q_{V_\gamma}R^{\SG}_Nf&=R_{\Phi_\gamma}f.
\end{align}
For continuous $f$, the sums are taken as rectangular limits in $\bv$.

Proposition~\ref{prop:quad} gives exact means up to total sampling level $\abs{\bm_\gamma}_1+n_\gamma$.
In a block with tile length $G_\gamma$, at most $G_\gamma$ sampling levels contribute on each shell $\abs{\bv}_1=N+\ell$ (Lemma~\ref{lem:block}(b)).
Now, we set the exactness threshold to $N+\lambda_\gamma$, allowing a higher exactness level on longer tiles to offset their larger shell counts while controlling the total number of nodes.

\begin{defi}[Over-resolution]\label{def:param}
For $\gamma\in\Gamma_N$ with $G_\gamma=2^j$, put
\begin{equation}\label{eq:lambda}
 \lambda_\gamma=\lambda(j)\coloneqq\max\{0,\lfloor j-2\log_2(1+j)\rfloor\},\qquad
 n_\gamma=N+\lambda_\gamma-\abs{\bm_\gamma}_1 .
\end{equation}
Thus, $n_\gamma=c-c'+\lambda_\gamma$ is the same for all blocks with this pivot and tile.
\end{defi}

Using the net averages $\tE_\gamma\coloneqq\tE_{\bm_\gamma,n_\gamma}$ from \eqref{eq:tE} in place of the exact means in \eqref{eq:exactblock} gives the Haar sampling algorithm
\begin{align}\label{eq:AN}
	A_Nf\coloneqq I^{\SG}_Nf+\sum_\gamma\Delta_{U_\gamma}\,\tE_\gamma\,Q_{V_\gamma}R^{\SG}_Nf .
\end{align}

\begin{figure}[ht]
	\centering
	\includegraphics{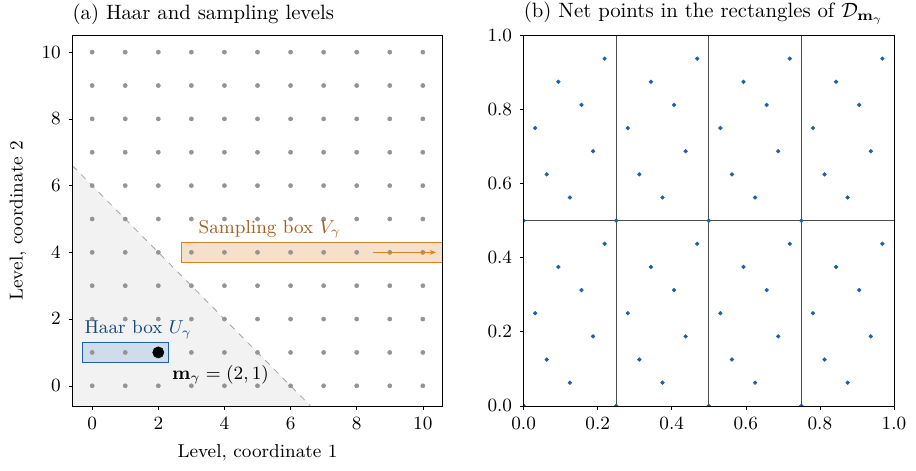}
	\caption{One block at level $N=6$. (a) The boxes $U_\gamma=\{0,1,2\}\times\{1\}$ and $V_\gamma=\{3,4,\dots\}\times\{4\}$, the rectangle shape $\bm_\gamma=(2,1)$ and the pivot $k_\gamma=1$.
	(b) The rectangles in $\cD_{\bm_\gamma}$, each with a scaled Hammersley set of $2^3$ points.}\label{fig:block}
\end{figure}

Figure~\ref{fig:block} shows a block with pivot $1$ and tile $J=\{1\}$, $I=\{4\}$ in coordinate $2$.
Since $W=1$, we have $s(u_1)=b+1=3$ for all $u_1\le b=2$, so all these pivot Haar levels form one block with $V^1=\{3,4,\dots\}$.
We first filter the residual with $(\Id-I_2)\otimes(I_4-I_3)$.
On each of the eight rectangles of shape $(2,1)$, we average the filtered residual over $2^3$ scaled Hammersley points.
Applying $E_2\otimes(E_1-E_0)$ to these averages keeps the Haar components in $U_\gamma$.
Here, the $I_2$ terms sample on $\mathcal G_6$, where the residual vanishes, so we need at most two residual values at each of the $2^6$ net points.

To bound the number of additional sampling sites, we count the net points block by block.
Each block $\gamma$ uses $2^{\abs{\bm_\gamma}_1}$ rectangles with $2^{n_\gamma}$ net points each, giving $2^{N+\lambda_\gamma}$ points.
After cancelling coincident terms within each stencil, we form $X_N$ by adding the remaining sites to $\mathcal G_N$, omitting sites on the grid where the residual vanishes.
Each stencil uses at most four sites, so $\abs{X_N}\le\abs{\mathcal G_N}+4\cdot2^N\sum_\gamma2^{\lambda_\gamma}$.
The following lemma bounds this sum and gives the summability needed in Section~\ref{sec:proof}.

\begin{lem}\label{lem:count}
With the quantities from Definition~\ref{def:param} in \eqref{eq:lambda}, we get for $r>1/2$ that
\begin{equation}
 \sum_\gamma 2^{\lambda_\gamma}\le C(N+1),\qquad
 \sum_{j\ge0}2^{-r\lambda(j)+j/2}\le C_r .
\end{equation}
In particular, we get $\abs{X_N}\le C\,2^N(N+1)$.
\end{lem}

\begin{proof}
For each $k\in\{1,2\}$ and $j\ge0$, there are at most $24(N+1)2^{-j}$ blocks $\gamma$ with $k_\gamma=k$ and $G_\gamma=2^j$ by Lemma~\ref{lem:block}(c).
Since $2^{\lambda(j)}\le1+2^j/(1+j)^2$, the first sum is bounded by $C(N+1)\sum_{j\ge0}(2^{-j}+(1+j)^{-2})$.
The second sum is bounded by $C_r\sum_{j\ge0}(1+j)^{2r}2^{-(r-1/2)j}$.
Thus, the node bound follows by counting the sparse-grid and stencil nodes.
\end{proof}

\begin{rem}[Node resolution and oversampling]\label{rem:resolution}
All nodes lie on the grid $2^{-N}\Z^2\cap[0,1)^2$.
Indeed, every node comes from a net point of a block $\gamma$ by rounding coordinates in the filter \eqref{eq:QV}.
In the tiled coordinate, the filter rounds to the grids $2^{-\max I}\Z$ and $2^{-(\min I-1)}\Z$, and $\max I\le N$ since $b=N-\max I\ge0$.
In the pivot coordinate $k$, the $2^{n_\gamma}$ scaled Hammersley points in a rectangle of side length $2^{-b}$ lie on the grid $2^{-(b+n_\gamma)}\Z$, and rounding keeps them there.
By \eqref{eq:lambda}, it holds $b+n_\gamma=N+\lambda_\gamma-\max J\le N$, since $\max J\ge G_\gamma-1\ge j\ge\lambda_\gamma$ for $G_\gamma=2^j$.

One could also choose $\lambda(j)=j$ in Definition~\ref{def:param}.
Then the second sum in Lemma~\ref{lem:count} is the geometric series $\sum_{j\ge0}2^{-(r-1/2)j}$, but the node count grows to $O(2^NN\log N)$.
\end{rem}

\begin{rem}[Reusing net points and filter values]\label{rem:net-reuse}
The blocks with the same pivot $k$ and tile $(J,I)$ differ only in $U^k$ and in the value $s_\gamma$.
They use the same rectangles $\cD_{\bm_\gamma}$ and the same local nets, which are all obtained from the single Hammersley set $\mathcal P_{N+\lambda_\gamma}$, see Section~\ref{sec:quad}.
Their filters \eqref{eq:QV} have the same factor $I_{\max I}-I_{\min I-1}$ in the tiled coordinate, since $V^i=I$.
In the pivot coordinate, the factor is $\Id-I_{s_\gamma-1}$, since $V^k=\{s_\gamma,s_\gamma+1,\dots\}$.
Hence, the residual values for the tiled factor are computed once for each pivot and tile, and only the pivot rounding level $s_\gamma-1$ changes from block to block.
\end{rem}

\subsection{Error analysis of the Haar sampling algorithm}\label{sec:proof}

The error comes from omitting near pairs and replacing exact means by net averages.
In the following, we write $g_\gamma=(\tE_\gamma-E_{\bm_\gamma})Q_{V_\gamma}R^{\SG}_Nf$ for the quadrature error before projection.
By \eqref{eq:exactblock}, the exact block corrections sum to $R_{\Pi_{\mathrm{far}}}f$, so \eqref{eq:ideal} gives
\begin{align}\label{eq:errformula}
 f-A_Nf=R_{\Pi_{\mathrm{near}}}f-\sum_\gamma\Delta_{U_\gamma}g_\gamma.
\end{align}
We use the following weighted overlap estimate for both terms.

\begin{lem}\label{lem:boxes}
	Let $1<p<\infty$ and $\Gamma$ be a finite index set.
	For $\gamma\in\Gamma$ let $U_\gamma\subset\N_0^2$ be finite, and let $w_\gamma>0$.
	Put $B=\sup_{\bu}\sum_{\gamma\in\Gamma:\,\bu\in U_\gamma}w_\gamma$.
	Then, for $f_\gamma\in L_p(\T^2)$, $\gamma\in\Gamma$, it holds
	\begin{equation}\label{eq:weighted-haar-bound}
	  \Biggl\|\sum_{\gamma\in\Gamma}\Delta_{U_\gamma}f_\gamma\Biggr\|_p
	  \le C_p\sqrt B \, \Biggl\|\biggl(\sum_{\gamma\in\Gamma}\abs{f_\gamma}^2/w_\gamma\biggr)^{1/2}\Biggr\|_p .
	\end{equation}
\end{lem}

\begin{proof}
	Orthogonality and weighted Cauchy--Schwarz give
	\begin{equation}\label{eq:weighted-haar-level}
		\Biggl|\Delta_{\bu}\biggl(\sum_{\gamma\in\Gamma}\Delta_{U_\gamma}f_\gamma\biggr)\Biggr|^2
		=\Biggl|\sum_{\gamma\in\Gamma:\,\bu\in U_\gamma}\Delta_{\bu}f_\gamma\Biggr|^2
		\le B\sum_{\gamma\in\Gamma}|\Delta_{\bu}f_\gamma|^2/w_\gamma .
	\end{equation}
	After summing \eqref{eq:weighted-haar-level} over $\bu$ and taking $L_p$ norms of the square roots, we apply the lower bound in \eqref{eq:haarlp} from Proposition~\ref{prop:haar} on the left.
	On the right, we put $h_\gamma=f_\gamma/\sqrt{w_\gamma}$ and $h_\varepsilon=\sum_{\gamma}\varepsilon_\gamma h_\gamma$ for independent Rademacher signs $(\varepsilon_\gamma)_{\gamma\in\Gamma}$ with expectation $\mathbb E_\varepsilon$.
	With the square function $S(g)\coloneqq(\sum_{\bu}\abs{\Delta_{\bu}g}^2)^{1/2}$, orthogonality of the signs gives $\sum_{\gamma}\sum_{\bu}\abs{\Delta_{\bu}h_\gamma}^2=\mathbb E_\varepsilon S(h_\varepsilon)^2$ pointwise.
	Moreover, $S(h_\varepsilon)(\bx)$ is the $\ell_2$-norm of the Rademacher sum $\sum_\gamma\varepsilon_\gamma(\Delta_{\bu}h_\gamma(\bx))_{\bu}$.
	Thus, Khintchine's inequality for $\ell_2$-valued coefficients at each $\bx$, Fubini's theorem, the upper bound in \eqref{eq:haarlp} for each fixed choice of signs, and the scalar Khintchine inequality at each $\bx$ give
	\begin{equation*}
		\Bigl\|\bigl(\mathbb E_\varepsilon S(h_\varepsilon)^2\bigr)^{1/2}\Bigr\|_p^p
		\le K_p^p\,\mathbb E_\varepsilon\norm{S(h_\varepsilon)}_p^p
		\le K_p^pc_p^p\,\mathbb E_\varepsilon\norm{h_\varepsilon}_p^p
		\le C_p\,\Biggl\|\biggl(\sum_{\gamma\in\Gamma}\abs{h_\gamma}^2\biggr)^{1/2}\Biggr\|_p^p .
	\end{equation*}
	For a Rademacher sum $X$ in a Hilbert space, the first step uses $(\mathbb E\norm X^2)^{1/2}\le K_p(\mathbb E\norm X^p)^{1/p}$.
	This follows from Jensen's inequality for $p\ge2$, and from Hölder's inequality between the moments of orders $p,2,4$ together with $\mathbb E\norm X^4\le3(\mathbb E\norm X^2)^2$ for $p<2$.
	Combining both sides gives \eqref{eq:weighted-haar-bound}.
\end{proof}

For the first term in \eqref{eq:errformula}, we use the following consequence of Lemma~\ref{lem:boxes}.

\begin{lem}\label{lem:schur}
	If $\Phi\subset\Lambda_N$ as in \eqref{eq:Lambda}, then it holds $\norm{R_{\Phi}f}_p\le C_{p,r}2^{-rN}\Sp$.
\end{lem}

\begin{proof}
	Let $U_{\bv}=\{\bu:(\bu,\bv)\in\Phi\}$ and $w_{\bv}=2^{-2r(\abs{\bv}_1-N)}$.
	For each $\bu$, the map $\bv\mapsto\bk=\bv-\bu\in\N_0^2$ is injective, and \eqref{eq:Lambda} gives $\abs{\bk}_1\le12(\abs{\bv}_1-N)$.
	Thus, the weighted overlap in Lemma~\ref{lem:boxes} satisfies
	\begin{align}
		B=\sup_{\bu}\sum_{\bv:\,(\bu,\bv)\in\Phi}w_{\bv}
		\le\sum_{\bk\in\N_0^2}2^{-r\abs{\bk}_1/6}<\infty.
	\end{align}
	With this uniform bound on $B$, we apply \eqref{eq:weighted-haar-bound} to finite subsums of $R_{\Phi}f=\sum_{\bv}\Delta_{U_{\bv}}f_{\bv}$.
	Since $f_{\bv}/\sqrt{w_{\bv}}=2^{-rN}2^{r\abs{\bv}_1}f_{\bv}$, the square-function norm is at most $2^{-rN}\Sp$ by \eqref{eq:Sp}.
	The bound passes to the full sum by absolute convergence.
\end{proof}

\begin{proof}[Proof of Theorem~\ref{thm:main} for the Haar sampling algorithm]
Lemmas~\ref{lem:near} and~\ref{lem:schur} give $\norm{R_{\Pi_{\mathrm{near}}}f}_p\le C2^{-rN}\Sp$.
For the second error contribution in \eqref{eq:errformula}, we first estimate each $g_\gamma$ using \eqref{eq:quadrature-bound}.
To control the rectangle means uniformly in $\bm_\gamma$, we use the strong maximal operator
\begin{equation}\label{eq:strong-maximal}
	\cM g(\bx)\coloneqq\sup_{Q : \bx \in Q}\frac1{\abs Q}\int_Q\abs{g(\by)}\,\diffd\by ,
\end{equation}
where $Q$ ranges over products of bounded intervals. The dyadic rectangle containing $\bx$ is among these, so $(E_{\bm}\abs g^\sigma)(\bx)\le\cM(\abs g^\sigma)(\bx)$.

Now, we choose $1/r<\sigma<\min\{p,2\}$ and put $B_{\bv}=2^{r\abs{\bv}_1}(\cM(\abs{f_{\bv}}^\sigma))^{1/\sigma}$.
By Corollary~\ref{lem:maxfs} with $q=2$,
we get $\norm{(\sum_{\bv}B_{\bv}^2)^{1/2}}_p\le C\Sp$.
Proposition~\ref{prop:pieces} gives absolute and uniform convergence of the series in \eqref{eq:exactblock}, so we can apply both means termwise.
By Proposition~\ref{prop:quad}, only shells $\abs{\bv}_1=N+\ell$ with $\ell>\lambda_\gamma$ contribute.
Thus, \eqref{eq:quadrature-bound} and the maximal bound give
\begin{equation}
 |g_\gamma|\le 2^{1-r(N+\lambda_\gamma)}
 \sum_{\ell>\lambda_\gamma}2^{-(r-1/\sigma)(\ell-\lambda_\gamma)}
 \sum_{\substack{\bv\in V_\gamma\\\abs{\bv}_1=N+\ell}} B_{\bv}.
\end{equation}
Each shell contains at most $G_\gamma$ terms by Lemma~\ref{lem:block}(b), so the sum of the squared coefficients is at most $G_\gamma\sum_{\ell>\lambda_\gamma}2^{-2(r-1/\sigma)(\ell-\lambda_\gamma)}$.
Cauchy--Schwarz gives
\begin{equation}\label{eq:block-error}
 |g_\gamma|^2\le C2^{-2rN}w_\gamma^2\sum_{\bv\in V_\gamma,\,\abs{\bv}_1>N}B_{\bv}^2,
 \qquad w_\gamma=2^{-r\lambda_\gamma}G_\gamma^{1/2}.
\end{equation}
Dividing \eqref{eq:block-error} by $w_\gamma$ and summing gives
\begin{equation}
 \sum_\gamma |g_\gamma|^2/w_\gamma\le C2^{-2rN}\sum_{\bv}B_{\bv}^2\sum_{\gamma:\,\bv\in V_\gamma}w_\gamma.
\end{equation}
The inner sum is the weighted overlap of the sampling boxes $V_\gamma$ at $\bv$, and Lemma~\ref{lem:boxes} uses the corresponding overlap of the Haar boxes $U_\gamma$.
For each pivot and length $2^j$, Lemma~\ref{lem:block}(c) gives at most $24$ boxes containing a given level in either case.
Summing the weights and using Lemma~\ref{lem:count}, we bound both overlaps by $48\smash[b]{\sum_{j\ge0}2^{-r\lambda(j)+j/2}}\le C_r$.
With these overlap bounds and the square-function estimate for $(B_{\bv})_{\bv}$, Lemma~\ref{lem:boxes} bounds the projected quadrature error by $C2^{-rN}\Sp$.
Adding the two contributions in \eqref{eq:errformula} and using \eqref{eq:Sp} gives the Haar error estimate.
Lemma~\ref{lem:count} bounds the number of nodes by $C2^N(N+1)$, and Remark~\ref{rem:resolution} shows that they lie on $2^{-N}\Z^2$.
Corollary~\ref{cor:trig} extends the estimate to $\Ablend$ and determines the order of the linear sampling numbers.
\end{proof}

\begin{rem}[Small smoothness]\label{rem:small}
	The problem still makes sense for $1/p<r\le1/2$, i.e.\ for $p>2$ and small smoothness, since $\mathbf W^r_p\subset C(\T^2)$ still holds.
	As far as we can see, the technique of this paper fails in this range, since both the sampling characterization in Proposition~\ref{prop:pieces} and the block estimate in Section~\ref{sec:proof} need $r>1/2$.
	A different technique is needed here, and we conjecture that the behavior of the linear sampling numbers is worse than $m^{-r}(\log m)^r$ by at least a $\log\log m$ factor.
\end{rem}

	\section{Extension to more than two variables}\label{sec:dimension}

For every fixed $d\ge2$, we extend the Haar sampling algorithm of Theorem~\ref{thm:main} by constructing an explicit set $X_N\subset 2^{-N}\Z^d\cap[0,1)^d$ of at most $C_d2^N(N+1)^{d-1}$ points and proving that the corresponding Haar sampling algorithm satisfies
\begin{equation}\label{eq:dimension-haar}
 \norm{f-A_Nf}_p\le C_{d,p,r}2^{-rN}\norm{f}_{\mathbf W^r_p(\T^d)}
 \quad\text{for }1<p<\infty,\quad \max\{1/p,1/2\}<r<1.
\end{equation}
The approach remains independent of $p$ and $r$.
Below, we outline the necessary modifications.

\emph{Means over dyadic rectangles by quasi-Monte Carlo.}
We compute the averages in \eqref{eq:tE} from one base-$2$ digital $(t,L+t,d)$-net on $[0,1)^d$ for each $L$, with $t$ depending only on $d$.
For example, we may take the first $2^{L+t}$ points of a Niederreiter digital $(t,d)$-sequence \cite[Sect.~8.1]{DP}.
The net gives exactly $2^t$ points in every dyadic rectangle of total level $L$, regardless of shape.
Fix a parent rectangle of shape $\bm$ with $\abs{\bm}_1\le L$ and put $n=L-\abs{\bm}_1$.
To control the node resolution, we round the net points down to level $m_k+n$ in a chosen coordinate $k$.
Each descendant of total level $L$ adds at most $n$ levels in that coordinate, so rounding keeps its $2^t$ points inside.
The $2^n$ descendants of a fixed shape of total level $L$ partition the parent, so averaging at the rounded points with multiplicity gives each mass $2^t/2^{n+t}=2^{-n}$.
Thus, the exactness statement in Proposition~\ref{prop:quad} and the approximation bound \eqref{eq:quadrature-bound} carry over.

\emph{Whitney tiles.}
To choose a common rectangle shape for each block, we use the tiles of Section~\ref{sec:tiles} with separation $d+1$ in place of $3$.
Lemma~\ref{lem:tiles} then takes the following form.

\begin{lem}\label{lem:tiles-d}
\begin{itemize}
\divide\itemsep by 2\relax
\divide\parsep by 2\relax
\item[(a)] The tiles $J\times I$ partition $\{(m,n)\in\N_0^2:m\le n\}$.
\item[(b)] For a tile of length $G$ containing $(m,n)$, we have $d(G-1)\le n-m\le2(d+1)G-1$ and $\max J\le\min I$.
\item[(c)] Every dyadic interval of levels occurs as $I$ in at most $2d+2$ tiles and as $J$ in at most $2d+2$ tiles.
\item[(d)] Lemma~\ref{lem:tiles}(d) holds with $d+1$ in place of $3$.
\end{itemize}
\end{lem}

\begin{proof}[Proof sketch]
The nesting argument of Lemma~\ref{lem:tiles}(a) gives the partition.
Failure of separation at length $2G$ bounds the index gap at length $G$ by $2d+1$, giving the upper bound in (b) and at most $2d+2$ partners in (c), one per gap.
Separation at length $G>1$ gives the lower bound and $\max J\le\min I$, and at $G=1$ both follow from $m\le n$. The monotonicity argument of Lemma~\ref{lem:tiles}(d) applies verbatim.
\end{proof}

\emph{Partition into near and far pairs.}
We use $\Pi_N$ from \eqref{eq:pairs} with $\bu,\bv\in\N_0^d$.
By Lemma~\ref{lem:tiles-d}(a), each coordinate pair $(u_i,v_i)$ belongs to a unique tile.
As in Section~\ref{sec:corrected}, we define the pivot $k$ of a pair as the first coordinate of maximal tile length, and the other coordinates are the tiled coordinates.
We call a pivot $k$ together with tiles $(J_i,I_i)$ of lengths $G_i$ in the tiled coordinates $i\ne k$ a \emph{family}, and write $c_i=\max I_i$ and $c_i'=\max J_i$.
The upper limit $b$ for the pivot Haar level of a far pair and the minimum required pivot tile length $W$ are then
\begin{equation}
 b=N-\sum_{i\ne k}c_i,\qquad
 W=\max\bigl(\{2G_i:i<k\}\cup\{G_i:i>k\}\bigr).
\end{equation}
The factor $2$ in $W$ excludes ties with earlier coordinates, since the tile lengths are powers of two.
As in \eqref{eq:far-near}, we split $\Pi_N$ into the far and near pairs
\begin{equation}\label{eq:far-near-d}
	\Pi_{\mathrm{far}}\coloneqq\Bigl\{(\bu,\bv)\in\Pi_N:\ u_k+\sum_{i\ne k}c_i\le N\Bigr\},\qquad
	\Pi_{\mathrm{near}}\coloneqq\Pi_N\setminus\Pi_{\mathrm{far}},
\end{equation}
where $k$ and $c_i$ are determined by the family of the pair.
Lemma~\ref{lem:near} then takes the following form.

\begin{lem}\label{lem:near-d}
The far and near pairs satisfy
\begin{align}
	\Pi_{\mathrm{far}}&\subset\bigl\{(\bu,\bv)\in\Pi_N:\ \abs{\bu}_1\le N\bigr\},\nonumber\\
	\Pi_{\mathrm{near}}&\subset\Lambda_N^{(d)}\coloneqq\bigl\{(\bu,\bv)\in\Pi_N:\ \abs{\bv-\bu}_1\le2d(d+1)(\abs{\bv}_1-N)\bigr\}.\label{eq:Lambda-d}
\end{align}
\end{lem}

\begin{proof}
For a far pair, Lemma~\ref{lem:tiles-d}(b) gives $u_i\le c_i'\le c_i$ for $i\ne k$, so $\abs{\bu}_1\le b+\sum_{i\ne k}c_i=N$.

For a near pair, set $\ell=\abs{\bv}_1-N$ and let $D$ be its maximal tile length.
Using $v_k-u_k\ge d(D-1)$ from Lemma~\ref{lem:tiles-d}(b) and $c_i-v_i\le D-1$ for $i\ne k$, we get
\begin{equation}
 -1\ge b-u_k=(v_k-u_k)-\sum_{i\ne k}(c_i-v_i)-\ell\ge D-1-\ell.
\end{equation}
Thus, it holds $D\le\ell$, and Lemma~\ref{lem:tiles-d}(b) gives $\abs{\bv-\bu}_1<2d(d+1)\ell$.
\end{proof}

For each family with $b\ge0$, we group the pivot Haar levels by their smallest admissible pivot sampling level, as in Section~\ref{sec:corrected}.

\begin{defi}[Construction of $\Gamma_N$ in $d$ variables]\label{def:blocks-d}
For each pivot Haar level $u_k\in\{0,\dots,b\}$, let $s(u_k)\coloneqq\min\{v_k>b:\ G_{u_k,v_k}\ge W\}$.
Thus, $s(u_k)=b+1$ if $W=1$ and $s(u_k)=\max\{b+1,W(\lfloor u_k/W\rfloor+d+1)\}$ otherwise.
For each value $s_\gamma$ of $s(u_k)$, the corresponding block $\gamma=(U_\gamma,V_\gamma,\bm_\gamma,k_\gamma)\in\Gamma_N$ is given by $k_\gamma=k$, $U_\gamma=U^1\times\dots\times U^d$, $V_\gamma=V^1\times\dots\times V^d$ and
\begin{equation}
 \begin{gathered}
 U^k=\{u_k\in\{0,\dots,b\}:s(u_k)=s_\gamma\},\qquad V^k=\{v_k\in\N_0:v_k\ge s_\gamma\},\\
 U^i=J_i,\quad V^i=I_i,\quad (\bm_\gamma)_i=c_i'\quad(i\ne k),\qquad (\bm_\gamma)_k=b .
 \end{gathered}
\end{equation}
We write $G_\gamma=\prod_{i\ne k}G_i$ for the product of the tile lengths in the tiled coordinates of $\gamma$.
\end{defi}

For $d=2$, this recovers Definition~\ref{def:blocks}.
For $W>1$, the formula for $s(u_k)$ follows from Lemma~\ref{lem:tiles-d}(d).
The shell count and overlap bounds of Lemma~\ref{lem:block} now involve all tiled lengths.

\begin{lem}\label{lem:block-d}
\begin{itemize}
\divide\itemsep by 2\relax
\divide\parsep by 2\relax
\item[(a)] The sets $\Phi_\gamma=(U_\gamma\times V_\gamma)\cap\Pi_N$ partition $\Pi_{\mathrm{far}}$.
On $U_\gamma\times V_\gamma$, we have $\bu\le\bm_\gamma\le\bv$ and $\abs{\bm_\gamma}_1\le N$.
\item[(b)] A sampling shell $\abs{\bv}_1=N+\ell$ meets $V_\gamma$ in at most $G_\gamma$ levels.
\item[(c)] For fixed $k$ and $G_i$, $i\ne k$, there are at most $C_d(N+1)^{d-1}/G_\gamma$ blocks.
Among these blocks, each level lies in at most $C_d$ boxes of each kind.
\end{itemize}
\end{lem}

\begin{proof}[Proof sketch]
\emph{(a)} For a far pair, $\abs{\bv}_1>N$ and $v_i\le c_i$ for $i\ne k$ give $u_k\le b<v_k$, so the partition argument of Lemma~\ref{lem:block}(a) applies.
Here, $k$ is the pivot of a pair with tiles $(J_i,I_i)$, $i\ne k$, if and only if the tile of $(u_k,v_k)$ has length at least $W$, since tile lengths are powers of two and $W$ is the maximum over all tiled coordinates.
Moreover, the tiles in all $d-1$ tiled coordinates are determined by the pair by Lemma~\ref{lem:tiles-d}(a).
The shape bounds follow from $u_k\le b<v_k$ and Lemma~\ref{lem:tiles-d}(b), with $\abs{\bm_\gamma}_1=b+\sum_{i\ne k}c_i'\le b+\sum_{i\ne k}c_i=N$.

\emph{(b)} On a fixed shell the tiled levels determine the pivot level, leaving at most $G_\gamma$ choices.

\emph{(c)} Each family gives at most $d+2$ blocks, since the values $s_\gamma$ lie among $b+1$ and the first $d+1$ multiples of $W$ above $b$.
For the block count, we multiply this bound by the $O_d((N+1)/G_i)$ interval pairs in each tiled coordinate, using $c_i\le N$ and Lemma~\ref{lem:tiles-d}(c).
For the overlaps, the given level fixes one interval per tiled coordinate, leaving only the boundedly many partner and pivot choices.
\end{proof}

\emph{The Haar sampling algorithm and its node count.}
We take $d$-fold tensor products of the univariate interpolation, averaging and Haar operators from Section~\ref{sec:spaces}.
For tiled lengths $G_i=2^{j_i}$, we write $G_\gamma=2^j$ with $j=\sum_{i\ne k}j_i$.
As in Definition~\ref{def:param}, we set the block's exactness level to $L=N+\lambda_\gamma$.
To offset the $O_d((1+j)^{d-2})$ tuples with sum $j$ in the node count, we take $\lambda_\gamma=\lambda(j)\coloneqq\max\{0,\lfloor j-d\log_2(1+j)\rfloor\}$, giving $2^{\lambda(j)-j}\lesssim(1+j)^{-d}$.
We share one net per $L$ and round the pivot coordinate to $b+n_\gamma$ by the rule above, with $n_\gamma=L-\abs{\bm_\gamma}_1$.

With the $d$-dimensional filter \eqref{eq:QV}, the shape bound in Lemma~\ref{lem:block-d}(a) gives the exact block correction \eqref{eq:exactblock}.
Replacing the exact means there by the net averages gives \eqref{eq:AN}.
Each net point now uses at most $2^d$ stencil values, so a block uses at most $2^d2^{L+t}$ function values.
As in Remark~\ref{rem:resolution}, the filter rounds each tiled coordinate $i$ to levels at most $\max I_i\le N$.
In the pivot coordinate, $b+n_\gamma=N+\lambda_\gamma-\smash[b]{\sum_{i\ne k}\max J_i}\le N$, since $\max J_i\ge G_i-1\ge j_i$ and $\lambda_\gamma\le j$.
Thus, all nodes lie on $2^{-N}\Z^d$.
The three-variable experiment in Section~\ref{sec:num} uses this shared-net construction.

For a fixed pivot and tuple of tiled lengths, Lemma~\ref{lem:block-d}(c) gives $O_d((N+1)^{d-1}2^{-j})$ blocks, each using $O_d(2^{N+\lambda(j)})$ function values.
Summing over pivots and the $\binom{j+d-2}{d-2}$ tuples with sum $j$ bounds the number of stencil sites by $C_d2^N(N+1)^{d-1}$ times the first of the sums
\begin{equation}\label{eq:dimension-count-sums}
 \sum_{j\ge0}\binom{j+d-2}{d-2}2^{\lambda(j)-j},
 \qquad
 \sum_{j\ge0}\binom{j+d-2}{d-2}2^{-r\lambda(j)+j/2}.
\end{equation}
In the first sum, $2^{\lambda(j)-j}\le 2^{-j}+(1+j)^{-d}$, so the summand is $O_d((1+j)^{-2})$.
As in Section~\ref{sec:algorithm-sample-complexity}, we add at most $2^N\binom{N+d-1}{d-1}$ sparse-grid points, giving $\abs{X_N}\le C_d2^N(N+1)^{d-1}$.
The second sum bounds both weighted overlaps in the error analysis.

\emph{Error analysis of the Haar sampling algorithm.}
By Lemma~\ref{lem:block-d}(a), the exact block corrections sum to $R_{\Pi_{\mathrm{far}}}f$, giving the error decomposition \eqref{eq:errformula}.
The proof of \eqref{eq:weighted-haar-bound} carries over using the $d$-variable Haar inequality in Remark~\ref{rem:d-variables}, so the estimate applies to both terms.
By Lemma~\ref{lem:near-d}, the Haar tail $\abs{\bu}_1>N$ is part of the near pairs.
For the near-pair term, the inclusion $\Pi_{\mathrm{near}}\subset\Lambda_N^{(d)}$ in Lemma~\ref{lem:near-d} gives $\smash[b]{\sum_{\bk\in\N_0^d}2^{-r\abs{\bk}_1/(d(d+1))}}<\infty$ in place of the geometric sum in the proof of Lemma~\ref{lem:schur}.
For the quadrature term, we control the rectangle means in \eqref{eq:quadrature-bound} by the strong maximal operator and use its vector-valued bound in Corollary~\ref{lem:maxfs}.
The shell count in Lemma~\ref{lem:block-d}(b) then gives \eqref{eq:block-error} with the same weight $\smash[t]{2^{-r\lambda_\gamma}G_\gamma^{1/2}}$.
By Lemma~\ref{lem:block-d}(c), summing these weights over the tuples of tiled lengths bounds both overlaps by the second sum in \eqref{eq:dimension-count-sums}, up to a constant depending on $d$.
Its summand is $O_{d,r}((1+j)^{d-2+dr}2^{-(r-1/2)j})$, which is summable for $r>1/2$.
Combining the two terms of \eqref{eq:errformula} and using the sampling estimate from Remark~\ref{rem:d-variables} gives \eqref{eq:dimension-haar}.

\section{Arbitrary smoothness via trigonometric Smolyak}\label{sec:trig}

The Haar sampling algorithm needs $r<1$, since the sampling pieces are only controlled by first differences.
For larger smoothness, we first apply trigonometric sparse-grid interpolation, that is, Smolyak's algorithm, \cite{Sm63}, built from univariate trigonometric interpolation, see \cite[p.~49]{DTU}.
We estimate its residual in the weaker norm $\mathbf W^s_p$ for $0<s<r$, gaining a factor $2^{-(r-s)N}$.
The Haar sampling algorithm then corrects the residual at an admissible $s<1$.

For $j\ge1$ let $\mathsf T_j$ interpolate at the sampling points $k2^{-j}$ on $\T$ using the trigonometric modes $-2^{j-1}\le n<2^{j-1}$.
Put $\mathsf T_0f=f(0)$ and $\mathsf T_{-1}=0$.
Explicitly, let $K_j(x)\coloneqq2^{-j}\sum_{n=-2^{j-1}}^{2^{j-1}-1}e^{2\pi inx}$ for $j\ge1$ and $K_0\equiv1$.
The $2^j$ modes of $K_j$ are distinct modulo $2^j$, so $K_j(k2^{-j})$ equals $1$ if $2^j$ divides $k$ and $0$ otherwise.
Hence, the interpolant is unique and, for $j\ge0$, it holds
\begin{equation}\label{eq:trig-kernel}
 \mathsf T_jf=\sum_{k=0}^{2^j-1}f(k2^{-j})\,K_j(\cdot-k2^{-j}).
\end{equation}
For $j\ge1$, up to the factor $2^{-j}$ and the additional mode $-2^{j-1}$, the kernel $K_j$ is the Dirichlet kernel $\sum_{\abs n<2^{j-1}}e^{2\pi inx}$.
Equivalently, the Fourier coefficients of $\mathsf T_jf$ are the discrete Fourier transform of the samples $(f(k2^{-j}))_{k=0}^{2^j-1}$, so $\mathsf T_jf$ can be computed by the FFT.
For $d\in\N$, we define
\begin{equation}\label{eq:trig-sparse-grid}
 T_N=\sum_{\abs{\bv}_1\le N}\bigotimes_{i=1}^d(\mathsf T_{v_i}-\mathsf T_{v_i-1}).
\end{equation}
This is exactly Smolyak's algorithm for the univariate operators $\mathsf T_j$ \cite{Sm63}, \cite[p.~49]{DTU}.
Here $\mathcal G_N$ is the union of the dyadic tensor grids of levels $\bv\in\N_0^d$ with $\abs{\bv}_1=N$.
Like $I^{\SG}_N$, the operator $T_N$ uses only values on $\mathcal G_N$ and interpolates there \cite[Lem.~2.8]{BU}.
To estimate $f-T_Nf$ in $\mathbf W^s_p$, we use the terms with $\abs{\bv}_1>N$ in the trigonometric sampling expansion.

\begin{prop}\label{thm:trig}
	Let $d\in\N$, $1<p<\infty$, $r>\max\{1/p,1/2\}$ and $0<s<r$.
	Then for all $N\in\N_0$ and $f\in\mathbf W^r_p(\T^d)$ it holds
	\begin{equation}\label{eq:trig-residual}
		\norm{f-T_Nf}_{\mathbf W^s_p}\le C\,2^{-(r-s)N}\norm f_{\mathbf W^r_p},
	\end{equation}
	with $C$ depending only on $d$, $p$, $r$ and $s$.
\end{prop}

\begin{proof}
	For $t\in\{r,s\}$, the space $\mathbf W^t_p$ coincides with $S^t_{p,2}F$ with equivalent norms \cite[Ch.~3]{DTU}.
	Below, we write $q_{\bv}\coloneqq\bigotimes_{i=1}^d(\mathsf T_{v_i}-\mathsf T_{v_i-1})$.
	These are the sampling operators $q^1_{\bv}$ of \cite[Sect.~2.2]{BU} after rescaling the torus, that is, $q_{\bv}f(\bx)=q^1_{\bv}[f(\cdot/(2\pi))](2\pi\bx)$.
	Indeed, under $x\mapsto2\pi x$, the kernel $K_j$ in \eqref{eq:trig-kernel} becomes the kernel $K^1_{\pi,j}(x)=2^{-j}\sum_{n=-2^{j-1}}^{2^{j-1}-1}e^{inx}$ of \cite[Sect.~2.1]{BU}, with the same modes, and the nodes $k2^{-j}$ become $2\pi k/2^j$.
	By periodicity, the index range $-2^{j-1}\le k<2^{j-1}$ used there gives the same sum as \eqref{eq:trig-kernel}.
	Thus, $\mathsf T_j$ is the operator $I^1_j$ of \cite{BU}, and $\mathsf T_{-1}=0$ matches the factor $\eta^1_0=I^1_0$ of $q^1_{\bv}$ in coordinates with $v_i=0$.
	By \cite[Thm.~5.13(i)]{BU} with $\theta=2$, the expansion $f=\sum_{\bv\in\N_0^d}q_{\bv}f$ converges unconditionally in $\mathbf W^r_p$.
	Subtracting $T_Nf$ as defined in \eqref{eq:trig-sparse-grid} gives
	\begin{equation}\label{eq:trig-tail}
		f-T_Nf=\sum_{\abs{\bv}_1>N}q_{\bv}f.
	\end{equation}
	Since $s>0$ and each $q_{\bv}f$ has frequencies $\abs{n_i}\le2^{v_i}$, \cite[Thm.~4.6]{BU} bounds the $\mathbf W^s_p$ norm of the tail in \eqref{eq:trig-tail}.
	Using $2^{s\abs{\bv}_1}\le 2^{-(r-s)N}2^{r\abs{\bv}_1}$ on that tail, we get
	\begin{align}
		\norm{f-T_Nf}_{\mathbf W^s_p}
		&\le C\Biggl\|\biggl(\sum_{\abs{\bv}_1>N}2^{2s\abs{\bv}_1}\abs{q_{\bv}f}^2\biggr)^{1/2}\Biggr\|_p\notag \\
		&\le C2^{-(r-s)N}\Biggl\|\biggl(\sum_{\bv\in\N_0^d}2^{2r\abs{\bv}_1}\abs{q_{\bv}f}^2\biggr)^{1/2}\Biggr\|_p
		\le C2^{-(r-s)N}\norm f_{\mathbf W^r_p},
	\end{align}
	where the last inequality is the square-function bound in \cite[Thm.~5.13(ii)]{BU}.
\end{proof}

The \emph{blended sampling algorithm} in Theorem~\ref{thm:main} for arbitrary smoothness is
\begin{equation}\label{eq:ANtrig}
 \Ablend f=T_N f+A_N(f-T_N f).
\end{equation}
Since $f-T_Nf$ vanishes on $\mathcal G_N\subset X_N$, we have $I^{\SG}_N(f-T_Nf)=0$, and hence
\begin{equation}
 \Ablend f=T_Nf+\sum_{\gamma}\Delta_{U_\gamma}\tE_\gamma Q_{V_\gamma}(f-T_Nf)
\end{equation}
uses only $f|_{X_N}$.
For $\max\{1/p,1/2\}<s<\min\{1,r\}$, the diagram below commutes since $\Id-\Ablend=(\Id-A_N)(\Id-T_N)$.
\begin{equation}\label{eq:trig-diagram}
	\begin{tikzcd}[column sep=large,row sep=large]
		\mathbf W^r_p \arrow[r,"\Id-T_N"] \arrow[dr,"\Id-\Ablend"'] & \mathbf W^s_p \arrow[d,"\Id-A_N"]\\
		& L_p
	\end{tikzcd}
\end{equation}
In Proposition~\ref{thm:trig}, we derived a bound for the horizontal arrow, and the Haar estimate at smoothness $s$ bounds the vertical one.

\begin{cor}\label{cor:trig}
	Let $d\ge2$, $1<p<\infty$ and $r>\max\{1/p,1/2\}$, and let $A_N$ be the Haar sampling algorithm from Sections~\ref{sec:whitney} and \ref{sec:dimension}.
	Then, for all $N\in\N_0$ and $f\in\mathbf W^r_p(\T^d)$, it holds
	\begin{equation}\label{eq:dimension-error}
		\norm{f-\Ablend f}_p\le C_{d,p,r}2^{-rN}\norm{f}_{\mathbf W^r_p(\T^d)}.
	\end{equation}
	Moreover, the linear sampling numbers of $\mathbf W^r_p(\T^d)$ in $L_p$ have the order $m^{-r}(\log m)^{(d-1)r}$.
\end{cor}

\begin{proof}
	We choose $s$ as in \eqref{eq:trig-diagram}.
	By \eqref{eq:dimension-haar} at smoothness $s$, we have $\norm{g-A_Ng}_p\le C2^{-sN}\norm g_{\mathbf W^s_p}$.
	Now, we apply this bound to $f-T_Nf$ in \eqref{eq:trig-diagram} and use Proposition~\ref{thm:trig} to obtain
	\begin{equation}
		\norm{f-\Ablend f}_p
		=\norm{(\Id-A_N)(f-T_Nf)}_p
		\le C2^{-sN}\norm{f-T_Nf}_{\mathbf W^s_p}
		\le C2^{-rN}\norm f_{\mathbf W^r_p}.
	\end{equation}
	By Lemma~\ref{lem:count} and Section~\ref{sec:dimension}, it holds $\abs{X_N}\le C_d2^N(N+1)^{d-1}$.
	Choosing the largest $N$ with $C_d2^N(N+1)^{d-1}\le m$ gives $2^N\asymp m/(\log m)^{d-1}$ and hence the upper rate in $m$.
	The linear widths in \cite[Sect.~4.5]{DTU} give the matching lower rate, see also \cite{Te93} and, for $p=2$, \cite{KSU15}.
\end{proof}

\begin{rem}[Universality]\label{rem:universal}
	The nodes $X_N$ and the operator $\Ablend$ depend only on $N$ and $d$.
	The intermediate smoothness $s$ in \eqref{eq:trig-diagram} only enters the analysis.
	Hence, a single algorithm attains the optimal order $m^{-r}(\log m)^{(d-1)r}$ simultaneously for all $1<p<\infty$ and all $r>\max\{1/p,1/2\}$.
\end{rem}

\begin{rem}[Smooth corrections]\label{rem:higher}
	Let $F_N g=\sum_{\abs{\bk}_1\le N}\delta_{\bk}g$ be the Fourier projection onto the hyperbolic cross, with blocks as in \eqref{eq:fourier-blocks}.
	Since $F_NT_N=T_N$ by \eqref{eq:trig-sparse-grid}, applying $F_N$ to \eqref{eq:ANtrig} gives the trigonometric polynomial $T_N f+F_N A_N(f-T_N f)$.
	Only the computed Haar correction is projected, so the algorithm uses the same values on $X_N$.
	By Littlewood--Paley at $r=0$, $F_N$ is uniformly bounded in $L_p$.
	For the omitted blocks with $\abs{\bk}_1>N$, \eqref{eq:mixed-sobolev-norm} gives $\norm{f-F_Nf}_p\le C2^{-rN}\norm f_{\mathbf W^r_p}$.
	Thus, $f-F_N\Ablend f=(\Id-F_N)f+F_N(f-\Ablend f)$ satisfies the bound in \eqref{eq:dimension-error}.
\end{rem}

	\section{Numerical experiments}\label{sec:num}

We compare sparse-grid interpolation and the net-corrected algorithms at the same level $N$ and, for the Haar algorithm, at the same number of function values.
The cusp example illustrates how the convergence depends on the error norm, and the shifted Weierstrass products let us compare with the Haar and Fourier projections.
For a numerical comparison of sparse grids and random points for polynomial approximation in high dimensions, see \cite{EgMiUl26}.

\subsection{Experimental setup}

The two-dimensional runs use the same nodes for $A_N$ in \eqref{eq:AN} and $\Ablend$ in \eqref{eq:ANtrig} at each level $N=4,\dots,13$.
The three-dimensional runs use the Haar algorithm of Section~\ref{sec:dimension} for $N=4,\dots,12$.
For quadrature in $d=3$, we use the digital $(0,L,3)$-net with points $(i2^{-L},\mathbf s_i)$, $0\le i<2^L$, where $(\mathbf s_i)_{i\ge0}$ is the two-dimensional Sobol sequence.
In the reported runs, we have $\lambda_\gamma=0$ for every block.

Throughout, we write SG for the piecewise constant sparse-grid interpolant $I_N^{\SG}$ and count each sampling site only once.
To match the budget $\abs{X_N}$, we start from the largest complete sparse grid that fits and use the remaining samples for hierarchical increments from the next shell.
We distribute these samples as evenly as the tensor-grid sizes allow and select the sites in bit-reversed order within each grid.

\begin{figure}[!t]
\centering
\includegraphics{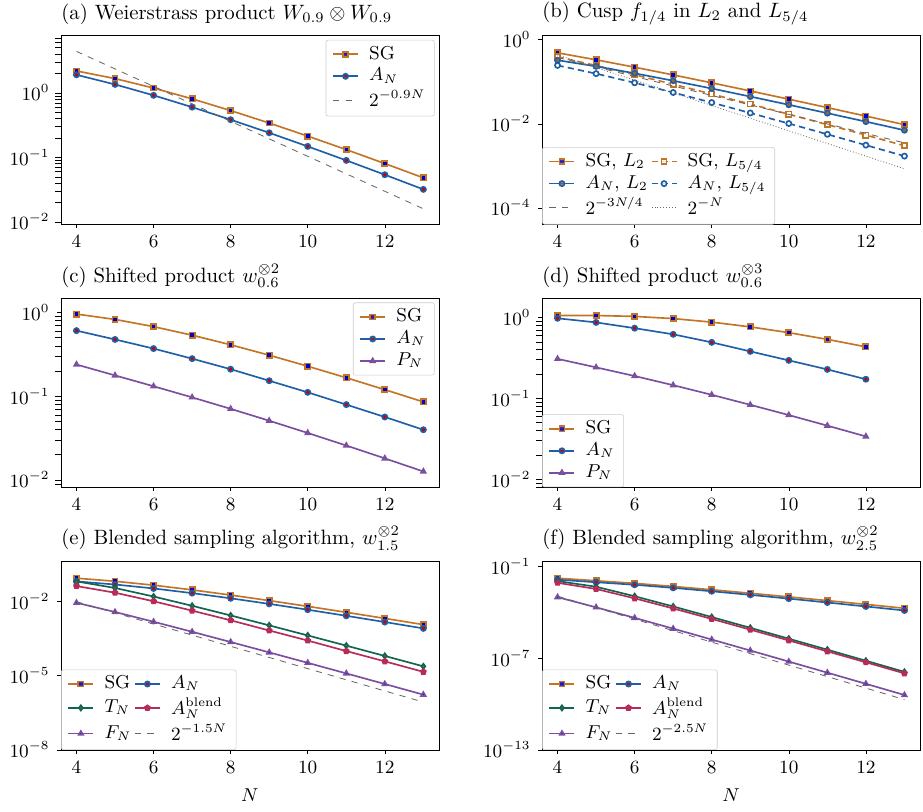}
\caption{Absolute errors at level $N$.
(a), (b) Sparse grid (SG) and Haar sampling algorithm $A_N$ for the Weierstrass product in $L_2$ and the cusp in $L_2$ and $L_{5/4}$.
(c), (d) SG, $A_N$ and the Haar projection $P_N$ for $w_{0.6}^{\otimes d}$ in $L_2$.
(e), (f) SG, $A_N$, trigonometric sparse-grid interpolation $T_N$, blended sampling $\Ablend$ and the Fourier projection $F_N$ in $L_2$.
The black lines show reference slopes.}\label{fig:num2}
\end{figure}

We use the following test functions.
\begin{itemize}
\item The Weierstrass product $W_{0.9}\otimes W_{0.9}$ with $W_r(x)=\sum_{j\ge0}2^{-rj}\cos(2\pi2^jx)\in H^{s}(\T)$, $s<r$.
Each cosine term has mean zero.
\item The cusp $f_{1/4}(\bx)=\tfrac32\prod_{i=1}^2(1-\abs{2(x_i\bmod1)-1})^{1/4}$ of \cite[Sect.~10.1.1]{KUV21}.
It lies in $\mathbf W^s_p$ for $s<1/4+1/p$, i.e.\ $s<3/4$ for $p=2$ and every $s<1$ for $p=5/4$.
The fractional cusps lie on the lines $x_1=0$ and $x_2=0$ on the torus.
\item The \emph{shifted Weierstrass product} $w_r^{\otimes d}$ with
\begin{equation}
w_r(x)=\sum_{j\ge1}2^{-rj}\sin^2(\pi2^jx)=\frac12\sum_{j\ge1}2^{-rj}\bigl(1-\cos(2\pi2^jx)\bigr)\in H^s(\T),\quad s<r.
\end{equation}
The name refers to the Weierstrass function $W_r$ above, without its term $j=0$. Up to the factor $1/2$, each term of $w_r$ is a cosine term of $W_r$ with the opposite sign, shifted by its amplitude, so that it is nonnegative, vanishes on the dyadic grid of its level and has a positive mean.
We use $r=0.6$ with $d=2,3$ for the Haar sampling algorithm and $r=1.5,2.5$ with $d=2$ for the blended sampling algorithm.
On each tensor grid in $\mathcal G_N$, a term with $\abs{\bj}_1>N$ has at least one level $j_i$ higher than the grid level in that coordinate, so the term vanishes on the grid.
The term still contributes its positive mean $2^{-d}2^{-r\abs{\bj}_1}$ to the integral, as in the sparse-grid lower bound of \cite{DU15}.
\end{itemize}

We compute the $L_2$ errors from analytic cell means and second moments of the tensor factors and use Parseval's identity for the trigonometric parts.
For the blended runs, the omitted tail after the first $48$ terms of $w_r$ is below the reported precision.
For the cusp in $L_{5/4}$, we estimate the error on each of two independently scrambled Sobol sets of $2^{19}$ points and average the estimates, using the same sets for every method.
As benchmarks, we use the Haar projection $P_N$ of rank $\abs{\mathcal G_N}$ (Lemma~\ref{lem:projection}) for the shifted product with $r=0.6$ and the Fourier projection $F_N$ from Remark~\ref{rem:higher} for $r=1.5,2.5$.
Both projections use integrals of the test function.

\subsection{Results}

At the same $N$, $A_N$ reduces the error of the sparse grid by $13\%$ to $34\%$ for the Weierstrass product, by $26\%$ to $33\%$ for the cusp in $L_2$ and by $36\%$ to $43\%$ in $L_{5/4}$ (Figure~\ref{fig:num2}(a), (b)).
At equal sample counts, the sparse grid gives a smaller error for the Weierstrass product throughout and for the cusp in both norms from $N=5$ on.

The cusp has higher mixed smoothness in $L_{5/4}$ than in $L_2$, and the errors of both methods decay faster in $L_{5/4}$ with the same nodes and the same linear map.
From $N=12$ to $N=13$ the error of $A_N$ decreases by the factor $0.62$ in $L_2$ and $0.55$ in $L_{5/4}$, somewhat less than the factors $2^{-3/4}\approx0.59$ and $2^{-1}=0.5$ of the reference slopes.
Large errors near the singularities have less influence on the $L_{5/4}$ norm because they occur on a set of small measure.
Since $\norm{\cdot}_{5/4}\le\norm{\cdot}_2$ on $\T^2$, the $L_2$ error bounds for least squares with random points \cite{KU,DKU} give in $L_{5/4}$ only the rate of the $L_2$ smoothness $3/4$.

For the shifted product $w_{0.6}^{\otimes d}$, Table~\ref{tab:shifted-errors} gives the errors at the same level $N$ and the ratio $\abs{X_N}/\abs{\mathcal G_N}$ of the sample counts.
\begin{table}[htbp]
\centering
\caption{Errors and sample counts for the shifted Weierstrass product $w_{0.6}^{\otimes d}$.
The columns SG, $A_N$ and $P_N$ give the $L_2$ errors at level $N$.}
\label{tab:shifted-errors}
\small
\setlength{\tabcolsep}{4.5pt}
\begin{tabular}{r|rrrr|rrrr}
 & \multicolumn{4}{c|}{$d=2$} & \multicolumn{4}{c}{$d=3$}\\
$N$ & SG & $A_N$ & $P_N$ & $\abs{X_N}/\abs{\mathcal G_N}$ & SG & $A_N$ & $P_N$ & $\abs{X_N}/\abs{\mathcal G_N}$\\\hline
4 & 0.957 & 0.607 & 0.239 & 2.2 & 1.055 & 0.975 & 0.308 & 2.3\\
5 & 0.827 & 0.477 & 0.177 & 2.4 & 1.055 & 0.867 & 0.241 & 2.6\\
6 & 0.678 & 0.371 & 0.132 & 2.6 & 1.029 & 0.736 & 0.189 & 2.9\\
7 & 0.536 & 0.281 & 0.097 & 2.8 & 0.966 & 0.618 & 0.145 & 3.3\\
8 & 0.411 & 0.210 & 0.071 & 3.0 & 0.874 & 0.492 & 0.111 & 4.7\\
9 & 0.309 & 0.153 & 0.051 & 3.1 & 0.764 & 0.380 & 0.083 & 5.4\\
10 & 0.228 & 0.111 & 0.036 & 3.3 & 0.648 & 0.294 & 0.062 & 6.0\\
11 & 0.166 & 0.079 & 0.026 & 3.5 & 0.535 & 0.228 & 0.046 & 6.4\\
12 & 0.120 & 0.056 & 0.018 & 3.6 & 0.433 & 0.172 & 0.034 & 6.8\\
13 & 0.086 & 0.040 & 0.013 & 3.8 &  &  &  & \\
\end{tabular}

\end{table}

Relative to the Haar projection $P_N$ at the same level $N$, the sparse-grid error ratio grows from $4.0$ to $6.8$ in $d=2$, roughly like $N^{1/2}$, while the ratio for $A_N$ grows from $2.5$ to $3.2$.
In $d=3$, the sparse-grid ratio grows from $3.4$ to $12.8$, roughly like $N$, while the ratio for $A_N$ grows from $3.2$ to $5.1$.
Since $w_{0.6}^{\otimes d}\notin\mathbf W^{0.6}_2$, the Haar estimates give $O(2^{-sN})$ for $1/2<s<0.6$, which is consistent with the growing ratios for $A_N$.
At equal sample counts, $A_N$ reduces the sparse-grid error by $8\%$ to $27\%$ in $d=2$ and by $8\%$ to $29\%$ in $d=3$.
In $d=2$ the gain narrows at higher levels as the node ratio increases.

At higher smoothness, Figure~\ref{fig:num2}(e), (f) shows the results for the blended sampling algorithm on $w_r^{\otimes2}$ with $r=1.5$ and $r=2.5$.
From $N=12$ to $N=13$ the errors of the two piecewise constant methods decrease by factors between $0.55$ and $0.56$ for both products.
The errors of $T_N$ and $\Ablend$ decrease by the factors $0.380$ and $0.376$ for $r=1.5$, and $0.188$ and $0.189$ for $r=2.5$.
The corresponding factors for $F_N$ are $0.370$ and $0.185$, compared with $2^{-1.5}\approx0.354$ and $2^{-2.5}\approx0.177$ for the reference slopes.
At the same level, the error of $\Ablend$ is $0.60$ to $0.65$ times that of $T_N$ for $r=1.5$ and $0.72$ to $0.80$ times for $r=2.5$.
Relative to $F_N$, the errors of $T_N$ and $\Ablend$ grow with $N$, much as the sparse-grid error grows relative to $P_N$ in Figure~\ref{fig:num2}(c).
Here again the test function belongs to $\mathbf W^s_2$ for $s<r$, so Theorem~\ref{thm:main} applies with any $s$ in $(1/2,r)$.

In two dimensions at $N=13$, the $274$ blocks use about $2.2\cdot10^6$ net points counted with multiplicity, as given by $\sum_\gamma2^{N+\lambda_\gamma}$.
After cancelling coincident stencil terms, omitting sites with known zero residual and counting each site only once, we obtain $\abs{X_N}=232\,640$ including the sparse grid, about $3.8$ times $\abs{\mathcal G_N}$.
In $d=3$ the node ratio grows from $2.3$ to $6.8$ over the reported levels.

	\paragraph{Acknowledgment.}
	TU is supported by the German Research Foundation (DFG) with grant Ul403/4-1. The authors thank Nicolas Nagel for valuable comments on earlier versions of this manuscript.  
	Several of the presented relations were developed with the
	assistance of LLMs by Anthropic and OpenAI. Additional verification, presentation and writing were carefully carried out by the authors.
	
	{\small\emergencystretch=1.5em
		\printbibliography
	}

	\appendix
	\counterwithin{thm}{section}
	\renewcommand{\theHthm}{\thesection.\arabic{thm}}
	\section{Tools from Fourier analysis}\label{sec:appendix}

Here, we collect the required tools from Fourier analysis in $d\ge1$ variables, see \cite{ST87,U06,Vy06}.
Write $\lVert\cdot\rVert_p$ for the $L_p(\T^d)$ norm or quasi-norm.
For $q=\infty$, use the supremum in place of each $\ell_q$ norm.
For $\mathbf b\in(0,\infty)^d$, let $\mathcal T(\mathbf b)$ be the trigonometric polynomials on $\T^d$ with frequencies $\abs{n_i}\le b_i$, $i=1,\dots,d$, and let
\begin{equation}\label{eq:peetre-d}
	P_{\mathbf b,a}g(\bx)\coloneqq\sup_{\by\in\R^d}\frac{\abs{g(\by)}}{\prod_{i=1}^d(1+b_i\abs{x_i-y_i})^a},\qquad g\in C(\T^d),
\end{equation}
be the Peetre maximal function. For locally integrable $g$ on $\R^d$, the strong maximal operator is given by
\begin{equation}\label{eq:strong-maximal-d}
	\cM g(\bx)\coloneqq\sup_{Q : \bx \in Q}\frac1{\abs Q}\int_Q\abs{g(\by)}\,\diffd\by ,
\end{equation}
where $Q$ ranges over products of $d$ bounded intervals. For $d=1$ this is the Hardy-Littlewood maximal function.
The directional Hardy-Littlewood operator $\cM_i$ takes the supremum of averages of $|g|$ over bounded intervals containing $x_i$, with the other coordinates fixed.

\begin{lem}[Peetre]\label{lem:peetre}
	Let $0<\sigma<\infty$ and $a\ge 1/\sigma$. Then there is a constant $C$ such that for all $\mathbf b\in(0,\infty)^d$, $g\in\mathcal T(\mathbf b)$ and $\bx \in \R^d$, it holds
	\begin{equation}\label{eq:peetre-maximal-2d}
		P_{\mathbf b,a}g(\bx)\le C\bigl(\cM(\abs g^\sigma)(\bx)\bigr)^{1/\sigma}.
	\end{equation}
\end{lem}

This is Peetre's inequality \cite{Pe75}, see also \cite[Sect.~1.3.1]{Tr83} and \cite[Ch.~1]{ST87}.
For the version with the strong maximal function and frequencies in rectangles, see \cite{ST87,U06,Vy06}.

\begin{lem}\label{lem:peetre-derivative}
	Let $a>0$ and $e\subset\{1,\dots,d\}$, and write $\partial^e=\prod_{i\in e}\partial_i$. Then there is a constant $C$ such that for all $\mathbf b\in[1,\infty)^d$, $g\in\mathcal T(\mathbf b)$ and $\bx\in\R^d$, it holds that
	\begin{equation}\label{eq:peetre-mixed-derivative}
		P_{\mathbf b,a}(\partial^e g)(\bx)\le C P_{\mathbf b,a}g(\bx)\prod_{i\in e}b_i.
	\end{equation}
\end{lem}

For one variable this is \cite[Sect.~1.3.1]{Tr83}. Since $\partial_i g\in\mathcal T(\mathbf b)$ for $g\in\mathcal T(\mathbf b)$, the general case follows by applying it in each coordinate of $e$.
For $b_i<1$ the space $\mathcal T(\mathbf b)$ contains only the frequency $0$ in direction $i$, so $\partial_i g=0$. We only need $\mathbf b=2^{\bk}$.

\begin{lem}[Fefferman-Stein]\label{lem:fefferman-stein}
	Let $1<p<\infty$ and $1<q\le\infty$. Then for all sequences $(g_k)$ of locally integrable periodic functions on $\R^d$ and $i=1,\dots,d$, it holds
	\begin{align}
		\biggl\|\Bigl(\sum_k\abs{\cM_i g_k}^q\Bigr)^{1/q}\biggr\|_p
		\le C\biggl\|\Bigl(\sum_k\abs{g_k}^q\Bigr)^{1/q}\biggr\|_p, \quad \,\,\,\,
		\biggl\|\Bigl(\sum_k\abs{\cM g_k}^q\Bigr)^{1/q}\biggr\|_p
		\le C^d\biggl\|\Bigl(\sum_k\abs{g_k}^q\Bigr)^{1/q}\biggr\|_p.\label{eq:fefferman-stein}
	\end{align}
	In particular $\cM_1,\dots,\cM_d$ and $\cM$ are bounded on $L_p$.
\end{lem}

\begin{proof}
	For the one-dimensional Hardy-Littlewood maximal operator, the inequality is proved in \cite{FS71}, and for $q=\infty$ it follows from $\sup_k\cM_i g_k(\bx)\le\cM_i(\sup_k\abs{g_k})(\bx)$, $\bx\in\R^d$, and the Hardy-Littlewood maximal theorem.
	Applying it in the variable $x_i$ for fixed other variables and integrating gives the first inequality, see \cite[Thms.~3.1.3 and 4.1.2]{U06}.
	Averaging over a product of intervals first in coordinate $d$, then in coordinate $d-1$, and so on, gives
	\begin{equation}\label{eq:strong-maximal-domination}
		\cM g\le\cM_1\cdots\cM_dg .
	\end{equation}
	Applying the first bound $d$ times, with $i=1,\dots,d$, gives the second, see also \cite{Ba75}.
\end{proof}

\begin{cor}\label{lem:maxfs}
	Let $0<p<\infty$, $0<q\le\infty$ and $0<\sigma<\min\{p,q\}$.
	Then there is a constant $C$, depending only on $d$, $p$, $q$ and $\sigma$, such that for all sequences $(g_k)$ of measurable periodic functions on $\R^d$ with finite right-hand side it holds
	\begin{equation}\label{eq:powered-maximal}
		\biggl\|\Bigl(\sum_k\bigl(\cM(\abs{g_k}^\sigma)\bigr)^{q/\sigma}\Bigr)^{1/q}\biggr\|_p
		\le C\biggl\|\Bigl(\sum_k\abs{g_k}^q\Bigr)^{1/q}\biggr\|_p .
	\end{equation}
\end{cor}

\begin{proof}
	Put $h_k\coloneqq\abs{g_k}^\sigma$, for which it holds $h_k\in L_{p/\sigma}(\T^d)$ with $p/\sigma>1$, so $h_k$ is locally integrable.
	The two sides of \eqref{eq:powered-maximal}, apart from $C$, are the $L_{p/\sigma}(\ell_{q/\sigma})$ norms of $(\cM h_k)$ and $(h_k)$ raised to $1/\sigma$.
	Thus, we can apply Lemma~\ref{lem:fefferman-stein}, since $p/\sigma>1$ and $q/\sigma>1$.
\end{proof}

\begin{samepage}
\begin{cor}[Vector-valued Peetre inequality]\label{cor:peetre-vector}
	Let $0<p<\infty$, $0<q\le\infty$ and $a>\max\{1/p,1/q\}$. Then for all $g_{\bk}\in\mathcal T(2^{\bk})$, $\bk\in\N_0^d$, it holds
	\begin{equation}\label{eq:peetre-vector}
		\biggl\|\Bigl(\sum_{\bk}\abs{P_{2^{\bk},a}g_{\bk}}^q\Bigr)^{1/q}\biggr\|_p
		\le C\biggl\|\Bigl(\sum_{\bk}\abs{g_{\bk}}^q\Bigr)^{1/q}\biggr\|_p .
	\end{equation}
\end{cor}

\begin{proof}
	Choose $\sigma$ with $1/a\le\sigma<\min\{p,q\}$, which is possible since $a>\max\{1/p,1/q\}$.
	By Lemma~\ref{lem:peetre}, $P_{2^{\bk},a}g_{\bk}(\bx)\le C(\cM(\abs{g_{\bk}}^\sigma)(\bx))^{1/\sigma}$ for all $\bx\in\R^d$.
	Corollary~\ref{lem:maxfs} gives the claim.
\end{proof}
\end{samepage}

\end{document}